\pdfoutput=1
\documentclass[11pt]{amsart}

\usepackage[margin=2.6cm]{geometry}
\usepackage{amsmath,amssymb,amsfonts}
\usepackage{mathtools}
\usepackage{booktabs}
\usepackage{enumitem}
\usepackage{xcolor}
\usepackage{tikz}
\usetikzlibrary{arrows.meta,calc,decorations.pathreplacing,positioning,shapes.geometric}
\usepackage{listings}
\usepackage{hyperref}
\hypersetup{colorlinks=true,linkcolor=blue!50!black,citecolor=blue!50!black,urlcolor=blue!50!black}

\theoremstyle{plain}
\newtheorem{theorem}{Theorem}[section]
\newtheorem{proposition}[theorem]{Proposition}
\newtheorem{lemma}[theorem]{Lemma}
\newtheorem{corollary}[theorem]{Corollary}
\newtheorem{thmx}{Theorem}

\theoremstyle{definition}
\newtheorem{definition}[theorem]{Definition}
\theoremstyle{remark}
\newtheorem{example}[theorem]{Example}
\newtheorem{remark}[theorem]{Remark}

\newcommand{\C}{\mathbb{C}}
\newcommand{\R}{\mathbb{R}}
\newcommand{\Z}{\mathbb{Z}}
\newcommand{\PP}{\mathbb{P}}
\newcommand{\cO}{\mathcal{O}}
\newcommand{\cE}{\mathcal{E}}
\newcommand{\cD}{\mathcal{D}}
\newcommand{\cA}{\mathcal{A}}
\newcommand{\cP}{\mathcal{P}}
\newcommand{\cI}{\mathcal{I}}
\newcommand{\Gr}{\mathrm{Gr}}
\newcommand{\Fl}{\mathrm{Fl}}
\newcommand{\GL}{\mathrm{GL}}
\newcommand{\U}{\mathrm{U}}
\newcommand{\SU}{\mathrm{SU}}
\newcommand{\Ep}{E_{+}}
\newcommand{\Em}{E_{-}}
\newcommand{\la}{\langle}
\newcommand{\ra}{\rangle}
\newcommand{\LGR}{L\U(p,q)}
\newcommand{\LKc}{LK_c}
\newcommand{\LGc}{L\U(n)}
\newcommand{\KF}{K(F)}
\newcommand{\inv}{\operatorname{inv}}

\newcommand{\rank}{\operatorname{rank}}

\newcommand{\Hom}{\mathrm{Hom}}
\newcommand{\m}{\mathbf m}
\newcommand{\wle}{\preceq_w}

\begin{document}

\title[Loop group orbits for $\U(p,q)$ and Matsuki orbits]{Matsuki duality for $\U(p,q)$ loop groups: classification, closure orders, parahoric and twisted versions, and hulls of Matsuki orbits}

\author{Irfan Ullah}
\address{Department of Sciences and Humanities, FAST National University of Computer and Emerging Sciences, Islamabad 44000, Pakistan}
\email{irfanullah@nu.edu.pk}

\author{Khurram Shabbir}
\address{Department of Mathematics, Government College University, Katchery Road, Lahore, Pakistan}
\address{Department of Industrial Engineering, Faculty of Engineering and Natural Sciences, Fenerbah\c{c}e University, Istanbul, Turkey}
\email{dr.khurramshabbir@gcu.edu.pk}


\begin{abstract}
Let $G=\GL_n(\C)$ with $n=p+q$, $K=\GL_p(\C)\times\GL_q(\C)$ and $G_\R=\U(p,q)$. Nadler, and Chen and Yi, established a Matsuki correspondence between orbits of $K(\!(t)\!)$ and of the real polynomial loop group $\LGR$ on the affine Grassmannian. We make this correspondence explicit for $\U(p,q)$. The symmetric orbits are detected by a torsion module and the real orbits by the splitting type of a vector bundle on $\PP^1$ built from an indefinite Hermitian form on polynomial loops, and explicit lattices lie on each dual pair. In these terms the known closure orders become weak majorisation of partitions, and we give explicit degenerations witnessing every cover relation. For every parahoric subgroup, after conjugation into $G(\cO)$, we compute the images of the stabilisers in the fibres over the affine Grassmannian, and reduce the orbit bijection and the intersection formula on each fibre to finite Matsuki duality for an explicit Levi pair. On the minuscule orbit $\Gr_k(\C^n)$ the untwisted duality is finite Matsuki duality coarsened to the null dimension, whereas the twisted duality restricts to finite Matsuki duality. As an application to complex analysis, we determine exactly when an untwisted loop family contains finite Matsuki orbits both with and without non-constant holomorphic germs; for twisted loops this never happens. On the minuscule slice the rank bound in the matrix-ball hull is the invariant of the symmetric loop orbit. Finally, we determine the holomorphic germs and holomorphic hulls of affine Matsuki intersections inside the fixed-point components of the fibres, which are products of finite Grassmannians.
\end{abstract}

\maketitle

%=====================================================================
\section{Introduction}
%=====================================================================

\subsection*{Background}
Let $G$ be a complex reductive group, $G_\R$ a real form, and $K$ the complexification of a maximal compact subgroup $K_c$ of $G_\R$. On a flag variety $G/P$, Matsuki duality \cite{Matsuki79,Matsuki88,BL02} is a bijection between $K$-orbits and $G_\R$-orbits. It reverses closure order, and corresponding orbits $\kappa$, $\gamma$ meet in a single compact $K_c$-orbit $M=\kappa\cap\gamma$, the \emph{Matsuki orbit}. Mirkovi\'c, Uzawa and Vilonen \cite{MUV92} lifted the duality to equivariant derived categories.

For loop groups, Nadler \cite{Nad04} established a Matsuki correspondence on the affine Grassmannian $\Gr$ between orbits of $K(\!(t)\!)$ and of the real polynomial loop group $LG_\R$. Both orbit sets are indexed by dominant real coweights, the $K(\!(t)\!)$-orbit poset is the order on real coweights restricted from the dominance order, and the correspondence is an anti-isomorphism of orbit posets \cite[Thms.~1.2, 1.3, 10.1]{Nad04}. Chen and Nadler \cite[Thms.~3.9, 9.1]{ChenNadler} treat the affine Matsuki correspondence for sheaves, including the gradient flow and its limiting compact loop group orbits. Chen and Yi \cite{CY} extended the correspondence to the affine flag variety and to twisted loop groups, connected it with real bundles on $\PP^1_\R$ and on the twistor line, and with Kottwitz sets. Their work treats the maximal parahoric and the Iwahori subgroup, and the orbits are parametrised combinatorially.

\subsection*{Aims}
In \cite{UllahAnnali} we studied the complex analysis of finite Matsuki orbits $M(a,b,c)$ of $\SU(p,q)$ in Grassmannians $\Gr_k(\C^{p+q})$. There, only constants are holomorphic near $M$ unless $M$ is of holomorphic type \cite[Def.~1.1, Thms.~D, F]{UllahAnnali}. For $k=p$ these orbits lie in the chart of graphs of linear maps $\Phi:\Ep\to\Em$. Let $\overline\cD=\{\Phi:\|\Phi\|\le1\}$ denote the closed operator-norm unit ball; this notation is used throughout. If $c\ge1$ and $p=q=c$ does not hold, every holomorphic germ along $M(p-c,0,c)$ extends to a neighbourhood of $\overline\cD\cap\{\rank\Phi\le c\}$ \cite[Thm.~6.7]{UllahAnnali}; this set is the polynomial hull of the rank-$c$ partial isometries computed by Kaup and Zaitsev \cite[Thm.~2.4]{KZ03}. In the square full-rank case $p=q=c$, the orbit $M(0,0,p)=\U(p)$ is its own holomorphic hull \cite[Prop.~6.8]{UllahAnnali}. Since $\Gr_k(\C^n)$ is a minuscule $G(\cO)$-orbit in $\Gr$, the two theories should be compared. This paper does so for $G_\R=\U(p,q)$. We first make the affine theory explicit, and then answer four questions it raises:
\begin{enumerate}[label=(\arabic*)]
\item What do Nadler's closure orders look like in terms of lattices, and how is each step realised geometrically?
\item Does Matsuki duality hold on all partial affine flag varieties, and how does it restrict to finite flag varieties?
\item What happens in the twisted case $\epsilon=-1$?
\item What is the complex-analytic structure of affine Matsuki intersections on finite-dimensional pieces, and which analytic features of finite Matsuki orbits are loop-invariant?
\end{enumerate}

\subsection*{Notation}
Let $n=p+q$ and $\C^n=\Ep\oplus\Em$ with orthonormal bases $e_1,\dots,e_p$ and $f_1,\dots,f_q$. Let $h$ be the Hermitian form of signature $(p,q)$ with $\Ep\perp_h\Em$, and $J=\mathrm{diag}(I_p,-I_q)$. Put
\[
K=\GL(\Ep)\times\GL(\Em),\qquad K_c=\U(\Ep)\times\U(\Em),\qquad F=\C(\!(t)\!),\qquad\cO=\C[\![t]\!].
\]
We use the lattice model $\Gr=G(F)/G(\cO)$ of $\cO$-lattices $\Lambda\subset F^n$, and set
\[
\KF=\GL_p(F)\times\GL_q(F),\qquad \LKc=\KF\cap\LGR,
\]
\[
\LGR=\{\gamma\in G[t,t^{-1}]:\gamma(S^1)\subset\U(p,q)\}.
\]
A \emph{partition} is $\m=(m_1\ge\dots\ge m_\ell>0)$, with $|\m|=\sum m_i$ and $\ell(\m)=\ell$. For two partitions we write
\[
\m'\wle\m\quad\text{if}\quad\sum_{i\le j}m'_i\le\sum_{i\le j}m_i\ \text{for all }j\ge1
\]
(weak majorisation), where both are padded with zeros, so that $m_i=0$ for $i>\ell(\m)$. Padding does not affect the relation: for $j\ge\ell(\m)$ the partial sum of $\m$ is $|\m|$, whatever the length to which it is padded, so $\wle$ is independent of $n$ and of the number of zeros appended. All partitions occurring here have at most $\min(p,q)$ parts. $\Gr$ carries the ind-Zariski and the ind-analytic (classical) topology; Theorem~\ref{thmD} says which one is used for which closures.

\subsection*{Main results}
For a lattice $\Lambda$ put $\Lambda_+=\Lambda\cap\Ep(F)$, $\Lambda'_+=\pi_+(\Lambda)$ and $T(\Lambda)=\Lambda'_+/\Lambda_+$. For $\ell(\m)\le\min(p,q)$ let
\[
\Lambda_\m=\bigoplus_{i\le\ell}\Bigl(\cO(e_i+f_i)\oplus t^{m_i}\cO(e_i-f_i)\Bigr)\oplus\bigoplus_{i>\ell}\cO e_i\oplus\bigoplus_{j>\ell}\cO f_j .
\]
On $\C[t,t^{-1}]^n$ let $B(x,y)=\sum_ih(x_i,y_i)$, the average of $h$ over $S^1$. Let $\cE_\Lambda$ be the bundle on $\PP^1$ obtained by gluing $\Lambda$ with its $B$-orthogonal $\Lambda^\perp$.

\begin{thmx}[Classification and explicit duality]\label{thmA}
\begin{enumerate}[label=\textup{(\roman*)}]
\item $\KF$-orbits on $\Gr$ are classified by the isomorphism type of $T(\Lambda)$. Hence $\KF\backslash\Gr\cong\{\m:\ell(\m)\le\min(p,q)\}$, with representatives $\Lambda_\m$, and $\inv(\Lambda,J\Lambda)=(\m,0,-\m^{\mathrm{rev}})$.
\item $\KF\Lambda_\m$ and $\LGR\,\Lambda_\m$ are dual under the Nadler--Chen--Yi correspondence, and $\KF\Lambda_\m\cap\LGR\,\Lambda_\m=\LKc\,\Lambda_\m$.
\item The splitting type of $\cE_\Lambda(1)$ is a complete invariant of $\LGR$-orbits. On $\LGR\Lambda_\m$ it is $\bigoplus_i(\cO(m_i)\oplus\cO(-m_i))\oplus\cO^{n-2\ell}$, and $B$ induces a form of signature $(p-\ell,q-\ell)$ on the weight-zero graded piece of $\Lambda_\m/t\Lambda_\m$ (Proposition~\ref{prop:fibregroups}).
\end{enumerate}
\end{thmx}

\begin{example}[The case $\U(1,1)$]\label{ex:U11}
Let $p=q=1$, $u=e+f$ and $w=e-f$, so that $h(u,u)=h(w,w)=0$ and $h(u,w)=2$. Then $\Lambda_{(\mu)}=\cO u\oplus t^\mu\cO w$ for $\mu\ge0$, and $\Lambda_\emptyset=\cO^2$.
\begin{itemize}
\item \emph{The symmetric invariant.} $\Lambda_+=\Lambda\cap\Ep(F)=t^\mu\cO e$ and $\pi_+(\Lambda)=\cO e$, so $T(\Lambda_{(\mu)})=\cO/t^\mu$. The group $\KF=F^\times\times F^\times$ only rescales $e$ and $f$, so it cannot undo the way $\Lambda$ glues the two coordinates; $T(\Lambda)$ measures how far $\Lambda$ is from splitting as $(\Lambda\cap\Ep(F))\oplus(\Lambda\cap\Em(F))$.
\item \emph{The real invariant.} $B(x,y)=\frac1{2\pi}\int_0^{2\pi}h\bigl(x(e^{i\varphi}),y(e^{i\varphi})\bigr)\,d\varphi$ is the average of $h$ over the circle, and $\LGR$ preserves it because each $\gamma(e^{i\varphi})$ preserves $h$. Here $\Lambda_{(\mu)}^\perp=t^{\mu-1}\C[t^{-1}]u\oplus t^{-1}\C[t^{-1}]w$ (Proposition~\ref{prop:bundle}), so $\cE_{\Lambda_{(\mu)}}=\cO(\mu-1)\oplus\cO(-\mu-1)$. Its space of sections $\Lambda\cap\Lambda^\perp$ is spanned by $u,tu,\dots,t^{\mu-1}u$: loops in $\Lambda$ that are $B$-orthogonal to all of $\Lambda$. So the real invariant measures how isotropic $\Lambda$ is for the averaged form, and a real loop cannot change it.
\item \emph{The minuscule slice} $S_1=\{\Lambda_V:V\in\PP^1\}$ (Figure~\ref{fig:sphere}). For $V=\Ep$ or $\Em$ the lattice $\Lambda_V$ is $\cO e\oplus t\cO f$ or $t\cO e\oplus\cO f$; both have type $\emptyset$, and $\mathrm{diag}(t,t^{-1})\in\LKc$ maps the first to the second. Every other line gives $T(\Lambda_V)=\C$, of type $(1)$. On the real side, the orbit of type $\emptyset$ meets $S_1$ in the two open discs of positive and of negative lines, and the orbit of type $(1)$ in the circle of null lines. So the dual pair of type $\emptyset$ meets in the two points $\{\Ep,\Em\}$, and the pair of type $(1)$ in the circle.
\item \emph{Closures.} The two points lie in the closure of their complement, so on the symmetric side $\emptyset$ lies below $(1)$; the circle lies in the closure of the discs, so on the real side $(1)$ lies below $\emptyset$. This is Theorem~\ref{thmD} in its smallest case.
\end{itemize}
\end{example}

\begin{thmx}[Closure orders, after Nadler]\label{thmD}
\[
\overline{\KF\Lambda_\m}=\bigsqcup_{\m'\wle\m}\KF\Lambda_{\m'},\qquad \overline{\LGR\,\Lambda_\m}=\bigsqcup_{\m\wle\m''}\LGR\,\Lambda_{\m''},
\]
where $\m',\m''$ range over partitions with at most $\min(p,q)$ parts. The first formula holds for closures in the ind-Zariski and in the ind-analytic topology; the second for closures in the ind-analytic topology. In particular affine Matsuki duality reverses closure order.
\end{thmx}

The two posets and their reversal are due to Nadler \cite[Thms.~1.2, 1.3, 10.1]{Nad04}; by Lemma~\ref{lem:dom}, his order on real coweights is weak majorisation of partitions. Section~\ref{sec:closure} gives a proof in terms of the invariants of Theorem~\ref{thmA}, with explicit degenerations: graph lattices on the symmetric side (Lemma~\ref{lem:Kfam}) and two families of lattices on the real side (Lemmas~\ref{lem:Rinc} and~\ref{lem:Rtr}). The topology matters on the real side: for $\U(1,1)$ the real orbit of type $(1)$ meets the slice $S_1=\PP^1$ in the isotropic circle, whose Zariski closure is the whole slice and contains lattices of type $\emptyset$.

\begin{thmx}[Parahoric Matsuki duality]\label{thmP}
Let $\cP\subset G(F)$ be any parahoric subgroup and $\Fl_\cP=G(F)/\cP$. There is a bijection $\KF\backslash\Fl_\cP\leftrightarrow\LGR\backslash\Fl_\cP$ such that corresponding orbits meet in a single $\LKc$-orbit. If $\cP\subset G(\cO)$ has reduction $\bar\cP\subset G$, then the images of the stabilisers of $\Lambda_\m$ in $\GL(\Lambda_\m/t\Lambda_\m)$ are $L_K\ltimes N^-$ and $L_R\ltimes N^+$ for an explicit pair $(L_K,L_R)$ in a Levi subgroup, and over the orbit $\KF\Lambda_\m$ of $\Gr$ the bijection is finite Matsuki duality for $(L_K,L_R)$, induced along the opposite parabolics. Over $\m=\emptyset$ it is the Matsuki duality of $\U(p,q)$ on $G/\bar\cP$.
\end{thmx}

For $V\in\Gr_k(\C^n)$ let $\Lambda_V=\{x\in\cO^n:x(0)\in V\}$; these form the minuscule slice $S_k\cong\Gr_k(\C^n)$. The finite orbits of \cite{UllahAnnali} are the $K$-orbits $\kappa(r,s)$, the $\U(p,q)$-orbits $O(a,b,c)$, and the Matsuki orbits $M(a,b,c)=\kappa(a,b)\cap O(a,b,c)$ with $c=k-a-b$. Write $\kappa^{(c)}$, $O^{(c)}$, $M^{(c)}$ for the unions over $a+b=k-c$.

\begin{thmx}[The minuscule slice, untwisted and twisted]\label{thmF}
Let $V\in M(a,b,c)$.
\begin{enumerate}[label=\textup{(\roman*)}]
\item \emph{Untwisted:}
\[
\KF\Lambda_V\cap S_k=\kappa^{(c)},\qquad \LGR\,\Lambda_V\cap S_k=O^{(c)},\qquad \LKc\Lambda_V\cap S_k=M^{(c)},
\]
and $\Lambda_V\in\LKc\Lambda_{(1^c)}$.
\item \emph{Twisted} ($\epsilon=-1$): for the twisted symmetric and real loop groups $K^{\rm tw}(F)$, $L\U(p,q)^{\rm tw}$ and their intersection $LK_c^{\rm tw}$,
\begin{gather*}
K^{\rm tw}(F)\Lambda_V\cap S_k=\kappa(a,b),\qquad L\U(p,q)^{\rm tw}\Lambda_V\cap S_k=O(a,b,c),\\
LK_c^{\rm tw}\Lambda_V\cap S_k=M(a,b,c).
\end{gather*}
\end{enumerate}
In both cases the two loop orbits through $\Lambda_V$ are dual and meet exactly in the $LK_c$-orbit, resp.\ $LK_c^{\rm tw}$-orbit, of $\Lambda_V$.
\end{thmx}

\begin{thmx}[Holomorphic type in loop families]\label{thmE}
Fix $1\le c\le\min(p,q,k,n-k)$. The untwisted family $M^{(c)}$ consists of the orbits $M(a,k-c-a,c)$ with
\[
\max(0,k-q)\le a\le\min(p-c,k-c),
\]
and $M^{(c)}$ is the intersection of one $\LKc$-orbit with $S_k$ (Theorem~\ref{thmF}(i)).
\begin{enumerate}[label=\textup{(\roman*)}]
\item A member is of holomorphic type (Definition~\ref{def:holtype}) iff it is $M(p-c,0,c)$ with $k=p$, or $M(0,q-c,c)$ with $k=q$. Thus: if $k\notin\{p,q\}$, no member is; if $k=p\ne q$, the only one is $M(p-c,0,c)$, and the family has another member iff $c<\min(p,q)$; symmetrically for $k=q\ne p$; if $k=p=q$, the two endpoints $a=0$ and $a=p-c$ are of holomorphic type, and a member not of holomorphic type exists iff $p-c\ge2$.
\item Consequently $M^{(c)}$ contains members with non-constant holomorphic germs and members with only constant germs iff either $k\in\{p,q\}$, $p\ne q$ and $c<\min(p,q)$, or $k=p=q$ and $p-c\ge2$. For instance, if $k=p$, $c<\min(p,q)$ and $p=q=c+1$ does not hold, then $M(p-c,0,c)$ and $M(p-c-1,1,c)$, the latter with only constant germs, lie in one $\LKc$-orbit. For twisted loops, $LK_c^{\rm tw}\Lambda_V\cap S_k=M(a,b,c)$ for every $V\in M(a,b,c)$, so the intersection of a twisted loop orbit with $S_k$ never contains orbits of both kinds.
\item Let $k=p$ and use the chart of graphs $W$ of maps $\Phi_W:\Ep\to\Em$. Then $\rank\Phi_W=\ell(T(\Lambda_W))$, so the chart meets $\KF\Lambda_{(1^{c'})}$ in $\{\rank\Phi=c'\}$. If $p=q=c$ does not hold, the set
\[
\overline\cD\cap\{\rank\Phi\le c\}=\overline\cD\cap\bigcup_{c'\le c}\KF\Lambda_{(1^{c'})}
\]
is a holomorphic hull of $M(p-c,0,c)$ in the sense of Definition~\ref{def:hull}. If $p=q=c$, then $M(0,0,p)=\U(p)$ is a holomorphic hull of itself. For $k=q$ the same holds in the chart of graphs $\Em\to\Ep$.
\end{enumerate}
\end{thmx}

\begin{thmx}[Affine Matsuki intersections on fixed components]\label{thmH}
Let $\cP_k\subset G(\cO)$ be the parahoric with $G(\cO)/\cP_k\cong\Gr_k(\C^n)$, and let $Z$ be the intersection of a dual pair of orbits on $\Fl_{\cP_k}$ lying over $\KF\Lambda_\m$. Then $Z$ meets the fibre $\Gr_k(Q_\m)$, $Q_\m=\Lambda_\m/t\Lambda_\m$, in a compact orbit $M'=M_0\times\prod_\mu M_\mu$ contained in a fixed-point component
\[
F_\alpha=Y_0\times\prod_\mu Y_\mu,\qquad Y_0=\Gr_{k_0}(V_0),\quad Y_\mu=\Gr_{a_\mu}(U_\mu)\times\Gr_{b_\mu}(W'_\mu),
\]
embedded in $\Gr_k(Q_\m)$ by $(A_w)_w\mapsto\bigoplus_wA_w$. All statements below concern germs and hulls in the complex manifold $F_\alpha$, not in the fibre $\Gr_k(Q_\m)$.
\begin{enumerate}[label=\textup{(\alph*)}]
\item $M_0$ is a Matsuki orbit of $\U(p-\ell,q-\ell)$ on $Y_0$. If $Y_0$ is a point, its germ algebra is $\C$. If $Y_0$ has positive dimension and one of $p-\ell$, $q-\ell$ is zero, then $M_0=Y_0$ and only constants occur. In the remaining cases $M_0$ is governed by \cite{UllahAnnali}.
\item $M_\mu$ is a Matsuki orbit of the pair $(\GL_r,\GL_r(\C))$ on $Y_\mu$, $r=\dim U_\mu$. If $Y_\mu$ is a point, its germ algebra is $\C$. If $Y_\mu$ has positive dimension, $M_\mu$ carries non-constant germs iff $a_\mu+b_\mu=r$ and $M_\mu=\{(A,A^\perp)\}$; then $0<a_\mu<r$, and $M_\mu$ is a maximal totally real submanifold which is its own holomorphic hull. Otherwise only constants occur.
\item $M'$ carries non-constant holomorphic germs iff one of its factors does.
\item The product of the factor hulls is a holomorphic hull of $M'$ in $F_\alpha$. Here a factor with only constant germs contributes its whole factor $Y_i$, and a factor with non-constant germs contributes the hull given by \cite{UllahAnnali} or by (b).
\end{enumerate}
\end{thmx}

Theorem~\ref{thmA}(ii) and the duality statements of Theorem~\ref{thmF} are deduced from \cite[Props.~30, 31]{CY} through the lattice dictionary of Theorem~\ref{thm:CY}. Everything else is proved here from these statements and the finite results of \cite{UllahAnnali}. The explicit lemmas were also checked by exact computer calculations (Appendix~\ref{sec:verify}).

\subsection*{Relation to earlier work}
\emph{Closure orders.} Besides Nadler's description of the posets \cite{Nad04}, Chen and Yi gave an algebraic proof of the closure relations for spherical orbits on loop spaces of symmetric varieties, over algebraically closed fields of characteristic different from two \cite[Thm.~18, \S3.2]{CY23}. Their proof uses elementary degenerations, including a rank-two calculation \cite[Prop.~20]{CY23}, and \cite[Prop.~17]{CY23} relates the loop space to $\KF\backslash\Gr$ when $K$ is connected, as it is here. Our graph lattices on the symmetric side are close to these degenerations; we have not found the real-side families of Lemmas~\ref{lem:Rinc} and~\ref{lem:Rtr} in the literature. The contribution of Sections~\ref{sec:sym}--\ref{sec:closure} is the explicit torsion and bundle invariants together with these families.

\emph{Affine flag varieties.} For the Iwahori subgroup, Tong \cite[Thm.~1.3]{Tong} classifies the $\GL_p(F)\times\GL_q(F)$-orbits on the affine flag variety by affine $(p,q)$-clans, over any field of characteristic different from two; Remark~\ref{rem:clans} compares this with our parametrisation. The affine Matsuki correspondence for sheaves, with its gradient flow, is due to Chen and Nadler \cite[Thms.~3.9, 9.1]{ChenNadler}, and for the Iwahori subgroup the orbit correspondence and its compatibility with the spherical one are \cite[Prop.~47, Thm.~48]{CY}. Theorem~\ref{thmP} adds the explicit images of the stabilisers and the reduction of the fibres to the Levi pairs $(L_K,L_R)$, for every parahoric subgroup. It concerns the orbit bijection and the intersection formula; closure orders on partial affine flag varieties are not considered here.

\emph{The twisted case.} Conjugation by $D(t)=\mathrm{diag}(I_p,tI_q)$ identifies the twisted symmetric orbits with the double cosets $\GL_n(\C[\![t]\!])\backslash\GL_n(\C(\!(t)\!))/\GL_n(\C(\!(t^2)\!))$ (Section~\ref{subsec:tw}). Over finite fields of odd characteristic these were classified by Jin \cite[Thm.~2.1]{Jin}, and over $\C$ normal forms are given in \cite[Rem.~61]{CY}. Our twisted invariants are used only on the minuscule slice, and Section~\ref{subsec:twclosure} discusses closure orders in the twisted case.

\emph{Hulls.} The polynomial and rational hulls of the compact matrix orbits are due to Kaup and Zaitsev \cite[Thm.~2.4]{KZ03}; see also \cite[Thm.~2.5]{KZ03} for continuous CR functions. The extension of germs in the ambient compact Grassmannian is \cite[Thm.~6.7]{UllahAnnali}, and the square full-rank exception is \cite[Prop.~6.8]{UllahAnnali}. Our contribution is the relation of these results to the loop-orbit invariants (Theorem~\ref{thmE}), and their application to products of finite Grassmannians (Theorem~\ref{thmH}).

\subsection*{What is new}
For $\U(p,q)$ the main new results are the explicit stabiliser images and the Levi reduction in Theorem~\ref{thmP}, the comparison of untwisted and twisted duality on the minuscule slice (Theorem~\ref{thmF}), and the analytic consequences (Theorems~\ref{thmE} and~\ref{thmH}). The explicit invariants and degenerations of Theorems~\ref{thmA} and~\ref{thmD} make the known theory concrete; they are computable from generators of a lattice by finite linear algebra (Appendix~\ref{sec:verify}). Some of the arguments are specific to $\U(p,q)$: the Goursat description of lattices and the torsion invariant use that $\theta$ is inner with $K=\GL_p\times\GL_q$. Others are not: Lemma~\ref{lem:BB} holds for any graded space with a Matsuki pair in the Levi subgroup, and the bundle $\cE_\Lambda$ uses only an invariant Hermitian form on loops. We restrict to $\U(p,q)$ because there the finite complex analysis is completely known \cite{UllahAnnali}.

%=====================================================================
\section{Preliminaries}\label{sec:prelim}
%=====================================================================

\subsection{Lattices}
Every lattice satisfies $t^N\cO^n\subset\Lambda\subset t^{-N}\cO^n$ for some $N$. The lattices with a fixed $N$ form a projective variety, and $\Gr$ is the increasing union of these. Intersection with $\C[t,t^{-1}]^n$ identifies lattices with polynomial lattices \cite[\S8.3]{PS86}, and we use both models. The connected components of $\Gr$ are indexed by $\operatorname{ind}\Lambda\in\Z$.

The relative position $\inv(\Lambda,\Lambda')$ is the dominant coweight $\lambda$ with $\Lambda'=\bigoplus t^{\lambda_i}\cO v_i$ for a basis $(v_i)$ of $\Lambda$. If $\lambda$ has positive part $\mu$ and negative part $-\nu$, then
\begin{equation}\label{eq:relpos}
\Lambda/(\Lambda\cap\Lambda')\cong\textstyle\bigoplus\cO/t^{\mu_i},\qquad \Lambda'/(\Lambda\cap\Lambda')\cong\bigoplus\cO/t^{\nu_i}.
\end{equation}
The set $\{(\Lambda,\Lambda'):\inv(\Lambda,\Lambda')\le\lambda\}$ is closed in $\Gr\times\Gr$, where $\le$ is the dominance order \cite[Prop.~2.1.5]{Zhu}.

\subsection{Involutions}
Fix $\epsilon\in\{1,-1\}$. Following \cite{CY}, put
\[
\theta(\gamma)(t)=J\gamma(\epsilon t)J,\qquad \eta(\gamma)(t)=J\bigl(\gamma(\epsilon\bar t^{-1})^*\bigr)^{-1}J,\qquad \eta_c(\gamma)(t)=\bigl(\gamma(\bar t^{-1})^*\bigr)^{-1}.
\]
Note that $\eta_c$ is independent of $\epsilon$ and $\theta=\eta_c\circ\eta$. For $\epsilon=1$:
\begin{itemize}
\item $G(F)^\theta=\KF$;
\item $G[t^{\pm1}]^\eta=\LGR$;
\item $G[t^{\pm1}]^{\eta_c}=\LGc$, the polynomial loops in $\U(n)$;
\item $G[t^{\pm1}]^{\theta,\eta}=\LKc$.
\end{itemize}
For $\epsilon=-1$ we write $K^{\rm tw}(F)=G(F)^\theta$, $L\U(p,q)^{\rm tw}=G[t^{\pm1}]^\eta$ and $LK_c^{\rm tw}=K^{\rm tw}(F)\cap L\U(p,q)^{\rm tw}$. Concretely, $\gamma\in L\U(p,q)^{\rm tw}$ iff $\gamma(-z)^*J\gamma(z)=J$ for $|z|=1$.

In all cases the constant subgroups $K\subset G(F)^\theta$, $\U(p,q)\subset G[t^{\pm1}]^\eta$ and $K_c\subset G[t^{\pm1}]^{\theta,\eta}$ are present. Let $\tau_\theta(x)=x\theta(x)^{-1}$.

\subsection{The results of Chen and Yi in lattice language}
Chen and Yi write $\Gr=G(\cO)\backslash G(F)$, with $G(F)$ acting on the right. The map $G(\cO)x\mapsto x^{-1}\cO^n$ identifies this with the lattice model and turns right multiplication by $g$ into left multiplication by $g^{-1}$. Hence the orbit $H\cdot x^{-1}\cO^n$ corresponds to the double coset $G(\cO)xH$.

\begin{theorem}[Nadler, Chen--Yi]\label{thm:CY}
Let $\epsilon=\pm1$. There is a bijection $\iota_0:G(F)^\theta\backslash\Gr\to G[t^{\pm1}]^\eta\backslash\Gr$ such that corresponding orbits meet in a single $G[t^{\pm1}]^{\theta,\eta}$-orbit. Let $y\in\LGc$ satisfy
\begin{equation}\label{eq:CYcond}
y(t)^{-1}J\,y(\epsilon t)\,J\in G\,t^\lambda\,G\qquad\text{for some }\lambda\in X_*(T),
\end{equation}
where $G$ denotes the constant loops. Then $\iota_0(G(F)^\theta y\cO^n)=G[t^{\pm1}]^\eta y\cO^n$, and
\[
G(F)^\theta y\cO^n\cap G[t^{\pm1}]^\eta y\cO^n=G[t^{\pm1}]^{\theta,\eta}y\cO^n .
\]
\end{theorem}

\begin{proof}
Put $x=y^{-1}$. Then $x$ is $\eta_c$-fixed and $\tau_\theta(x)=y(t)^{-1}Jy(\epsilon t)J$. Since $\eta_c$ commutes with $\theta$, $\tau_\theta(x)$ is $\eta_c$-fixed; and $\tau_\theta(x)\theta(\tau_\theta(x))=1$. So \eqref{eq:CYcond} is the hypothesis of \cite[Prop.~30]{CY}, which is stated for both values of $\epsilon$.
\begin{itemize}
\item \cite[Prop.~30(ii)]{CY} gives $G(\cO)xG(F)^\theta\cap G(\cO)xG[t^{\pm1}]^\eta=G(\cO)xG[t^{\pm1}]^{\theta,\eta}$, which is the intersection statement.
\item The proof of \cite[Prop.~31]{CY}, which uses \cite[Thm.~22, Prop.~20]{CY} and, for $\epsilon=-1$, \cite[Props.~25, 28]{CY}, shows that $\iota_0(G(\cO)xG(F)^\theta)=G[t]xG[t^{\pm1}]^\eta$. This is the first statement.
\item For $\epsilon=1$, $\iota_0$ is Nadler's correspondence \cite[proof of Prop.~31]{CY}.
\end{itemize}
\end{proof}

\subsection{The finite theory}\label{subsec:finite}
From \cite{UllahAnnali}, for $\Gr_k(\C^n)$:
\begin{enumerate}[label=(F\arabic*)]
\item\label{F1} The $\U(p,q)$-orbits are the $O(a,b,c)$ with $a+b+c=k$, $a+c\le p$, $b+c\le q$ \cite[Prop.~4.1]{UllahAnnali}.
\item\label{F2} The $K$-orbits are the $\kappa(r,s)=\{\dim V\cap\Ep=r,\ \dim V\cap\Em=s\}$ \cite[Prop.~4.2]{UllahAnnali}.
\item\label{F3} $\kappa(a,b)$ is dual to $O(a,b,c)$, and $M(a,b,c)=\{W_+\oplus W_-\oplus N\}$ is a single $K_c$-orbit \cite[Thm.~4.5]{UllahAnnali}.
\item\label{F4} The hulls and CR functions of \cite[Thms.~C, D, F]{UllahAnnali}, recalled in Definitions~\ref{def:holtype} and~\ref{def:hull} and the paragraph after them.
\end{enumerate}

\subsection{Holomorphic type and holomorphic hulls}\label{subsec:analytic}
For a compact set $S$ in a complex manifold $Y$, $\cO(S)$ denotes the algebra of germs of holomorphic functions along $S$, i.e.\ of functions holomorphic on some open neighbourhood of $S$, two being identified if they agree near $S$.

\begin{definition}[{\cite[Def.~1.1]{UllahAnnali}}]\label{def:holtype}
The Matsuki orbit $M(a,b,c)\subset\Gr_k(\C^n)$ is of \emph{holomorphic type} if $b=0$ and $k=p$, or $a=0$ and $k=q$.
\end{definition}

If $b=0$ and $k=p$, every $W\in M(a,0,c)$ meets $\Em$ trivially, so it is the graph of a linear map $\Phi:\Ep\to\Em$. In the affine chart $\cA=\{W\cap\Em=0\}\cong\Hom(\Ep,\Em)$ the open orbit $O(p,0,0)$ is the matrix ball $\cD=\{\|\Phi\|<1\}$, the bounded symmetric domain of $\SU(p,q)$, and $M(p-c,0,c)$ is the set of partial isometries of rank $c$. The case $a=0$, $k=q$ is the same with $\Ep$ and $\Em$ exchanged. Point orbits are included: $\{\Ep\}=M(p,0,0)$ when $k=p$, and $\{\Em\}=M(0,q,0)$ when $k=q$.

\begin{definition}[{\cite[Def.~3.2]{UllahAnnali}}]\label{def:hull}
Let $S\subset Y$ be compact. A compact set $\widehat S\supset S$ is a \emph{holomorphic hull} of $S$ in $Y$ if
\begin{enumerate}[label=(H\arabic*)]
\item for every open $U\supset S$ and every $f\in\cO(U)$ there are an open set $\Omega\supset\widehat S$ and $F\in\cO(\Omega)$ with $F=f$ on some open neighbourhood of $S$; and
\item for every $y\in Y\setminus\widehat S$ there are an open $U\supset S$ and $f\in\cO(U)$ such that no connected open set $\Omega\supset\widehat S\cup\{y\}$ carries an $F\in\cO(\Omega)$ with $F=f$ near $S$.
\end{enumerate}
\end{definition}

Thus (H1) says that every germ along $S$ extends to a neighbourhood of $\widehat S$, and (H2) that no further point can be added for all germs at once. This notion differs from the classical envelope of holomorphy, and uniqueness of holomorphic hulls is not needed below. If $Y$ is compact and connected and $\cO(S)=\C$, then $Y$ is a holomorphic hull of $S$: (H1) holds since constants extend, and (H2) is vacuous. The results of \cite{UllahAnnali} used below are: for $c\ge1$, a Matsuki orbit carries non-constant germs iff it is of holomorphic type \cite[Thms.~D, F]{UllahAnnali}; and in the chart $\cA$, with $k=p$ and $c\ge1$, the set $\overline\cD\cap\{\rank\Phi\le c\}$ is a holomorphic hull of $M(p-c,0,c)$ unless $p=q=c$, in which case $M(0,0,p)=\U(p)$ is a holomorphic hull of itself \cite[Thm.~6.7, Prop.~6.8]{UllahAnnali}.

%=====================================================================
\section{Symmetric loop group orbits}\label{sec:sym}
%=====================================================================

\begin{lemma}[Goursat]\label{lem:goursat}
For a lattice $\Lambda$, the sets $\Lambda_\pm=\Lambda\cap E_\pm(F)$ and $\Lambda'_\pm=\pi_\pm(\Lambda)$ are lattices. There is a unique $\cO$-isomorphism $\psi_\Lambda:\Lambda'_+/\Lambda_+\to\Lambda'_-/\Lambda_-$ with
\[
\Lambda=\{x_++x_-:\ x_\pm\in\Lambda'_\pm,\ \psi_\Lambda(\bar x_+)=\bar x_-\}.
\]
Conversely, any such data define a lattice.
\end{lemma}

\begin{proof}
The bounds $t^N\cO^n\subset\Lambda\subset t^{-N}\cO^n$ pass to $\Lambda_\pm$ and $\Lambda'_\pm$. For $x_+\in\Lambda'_+$ pick $x\in\Lambda$ with $\pi_+x=x_+$ and put $\psi(x_+)=\pi_-x\bmod\Lambda_-$. Two choices differ by an element of $\Lambda_-$, so $\psi$ is well defined; it is surjective. Its kernel is $\Lambda_+$, because $\pi_-x\in\Lambda_-\subset\Lambda$ forces $x_+=x-\pi_-x\in\Lambda_+$.
\end{proof}

\begin{lemma}\label{lem:lift}
Let $L\subset L'$ be lattices in $F^m$.
\begin{enumerate}[label=\textup{(\roman*)}]
\item $\GL_m(F)$ is transitive on pairs $L\subset L'$ with $L'/L$ of a given isomorphism type.
\item The stabiliser of $(L,L')$ surjects onto $\mathrm{Aut}_\cO(L'/L)$.
\end{enumerate}
\end{lemma}

\begin{proof}
(i) This is the Smith normal form over $\cO$.

(ii) Take $L'=\cO^m$ and $L=D\cO^m$ with $D=\mathrm{diag}(t^{m_1},\dots,t^{m_\ell},1,\dots)$. An endomorphism $(c_{ij})$ of $T=\bigoplus\cO/t^{m_i}$ has $c_{ij}\in t^{\max(0,m_i-m_j)}\cO/t^{m_i}$. Lift it entrywise to $A$, extended by the identity on the remaining coordinates. Then $(AD)_{ij}\in t^{\max(m_i,m_j)}\cO$, so $AL\subset L$. If $(c_{ij})$ is invertible, then so is its reduction on $T/tT$, which is $(A_{ij}(0))_{i,j\le\ell}$. Hence $A\in\GL_m(\cO)$, and $AL=L$.
\end{proof}

\begin{theorem}\label{thm:A}
\begin{enumerate}[label=\textup{(\roman*)}]
\item $T(g\Lambda)\cong T(\Lambda)$ for $g\in\KF$.
\item $\Lambda,\Theta$ lie in one $\KF$-orbit iff $T(\Lambda)\cong T(\Theta)$.
\item $T$ occurs iff its partition has at most $\min(p,q)$ parts. Moreover $T(\Lambda_\m)\cong\bigoplus\cO/t^{m_i}$.
\item Every $\KF$-orbit meets every component of $\Gr$.
\item $\inv(\Lambda,J\Lambda)=\lambda_\m:=(\m,0^{n-2\ell},-\m^{\rm rev})$ if $T(\Lambda)$ has partition $\m$.
\end{enumerate}
\end{theorem}

\begin{proof}
(i) $g$ preserves $E_\pm(F)$, so $(g\Lambda)_+=g_+\Lambda_+$ and $(g\Lambda)'_+=g_+\Lambda'_+$.

(ii) By Lemma~\ref{lem:lift}(i), applied in $\GL_p(F)$ and $\GL_q(F)$, some $g\in\KF$ moves the four lattices of $\Lambda$ to those of $\Theta$. By Lemma~\ref{lem:lift}(ii) some $(1,g'_-)$ fixing them corrects the gluing isomorphism. Conclude with Lemma~\ref{lem:goursat}.

(iii) $T$ is a quotient of $\Lambda'_+\cong\cO^p$ and of $\Lambda'_-\cong\cO^q$; conversely, Lemma~\ref{lem:goursat} realises any such $T$. For $\Lambda_\m$: in the plane $\la e_i,f_i\ra$ put $u=e_i+f_i$ and $w=e_i-f_i$. Then $\alpha u+\beta t^mw\in\Ep(F)$ iff $\alpha=\beta t^m$, and then it equals $2\beta t^me_i$. So the plane contributes $\cO/t^m$ to $T$.

(iv) $(\mathrm{diag}(t,1,\dots,1),1)\in\KF$ changes the index by one.

(v) $J\Lambda$ is glued from the same four lattices by $-\psi_\Lambda$. Hence $\Lambda\cap J\Lambda=\Lambda_+\oplus\Lambda_-$, and both $\Lambda/(\Lambda\cap J\Lambda)$ and $J\Lambda/(\Lambda\cap J\Lambda)$ are isomorphic to $T$. Apply \eqref{eq:relpos}.
\end{proof}

\begin{remark}\label{rem:CYsym}
By the dictionary of Section~\ref{sec:prelim}, the $G(\cO)$-double coset of $\tau_\theta(y^{-1})=y^{-1}JyJ$ is $\inv(y\cO^n,Jy\cO^n)$. So $\lambda_\m$ is the coweight indexing the image of $\KF\Lambda_\m$ in the parametrisation of \cite[Thm.~13]{CY}. The condition $\lambda=-w_0\lambda$ of \cite[(5)]{CY} ($w_1=w_0$ for the inner involution $\mathrm{Ad}\,J$) is visible.
\end{remark}

%=====================================================================
\section{Explicit dual pairs and real orbits}\label{sec:dual}
%=====================================================================

Let $u_\m\in\U(n)$ send the coordinate pair $(e_i,f_i)$ to $((e_i+f_i)/\sqrt2,(e_i-f_i)/\sqrt2)$ for $i\le\ell$ and fix the other basis vectors. Let $t^\nu$ be diagonal with exponent $m_i$ in the $f_i$-slot ($i\le\ell$) and $0$ elsewhere. Then
\[
\Lambda_\m=y_\m\cO^n,\qquad y_\m=u_\m t^\nu\in\LGc .
\]

\begin{lemma}\label{lem:tau}
For $\epsilon=1$, the matrix $y_\m(t)^{-1}Jy_\m(t)J$ is block diagonal, with block
\[
\begin{pmatrix}0&-t^{m_i}\\t^{-m_i}&0\end{pmatrix}
\]
on the slots $(e_i,f_i)$ and $1$ elsewhere. In particular it lies in $G\,t^{\lambda_\m}G$.
\end{lemma}

\begin{proof}
On each plane, $u_\m^{-1}Ju_\m$ is the swap. Conjugating by $\mathrm{diag}(1,t^{m_i})$ and multiplying by $\mathrm{diag}(1,-1)$ gives the block. Off the planes all factors are diagonal and the product is $J^2=1$.
\end{proof}

\begin{proof}[Proof of Theorem~\ref{thmA}(i),(ii)]
Part (i) is Theorem~\ref{thm:A}. For (ii), Lemma~\ref{lem:tau} verifies \eqref{eq:CYcond}, and Theorem~\ref{thm:CY} applies.
\end{proof}

\begin{corollary}\label{cor:realclass}
$\m\mapsto\LGR\,\Lambda_\m$ is a bijection from partitions with $\ell(\m)\le\min(p,q)$ onto $\LGR\backslash\Gr$.
\end{corollary}

\begin{proof}
$\iota_0$ is bijective and maps $\KF\Lambda_\m$ to $\LGR\,\Lambda_\m$.
\end{proof}

\subsection{The real invariant}
The form $B$ satisfies $B(\gamma x,\gamma y)=B(x,y)$ for $\gamma\in\LGR$, and $B(tx,y)=B(x,t^{-1}y)$. For a polynomial lattice $\Lambda$, the orthogonal $\Lambda^\perp=\{y:B(\Lambda,y)=0\}$ is a $\C[t^{-1}]$-lattice, with $t^{-N-1}\C[t^{-1}]^n\subset\Lambda^\perp\subset t^{N-1}\C[t^{-1}]^n$. Moreover $(\gamma\Lambda)^\perp=\gamma\Lambda^\perp$ for $\gamma\in\LGR$. Let $\cE_\Lambda$ be the gluing of $\Lambda$ over $\operatorname{Spec}\C[t]$ and $\Lambda^\perp$ over $\operatorname{Spec}\C[t^{-1}]$. Multiplication by $\gamma\in\LGR$ gives $\cE_\Lambda\cong\cE_{\gamma\Lambda}$, and
\begin{equation}\label{eq:h0}
h^0(\cE_\Lambda(j))=\dim(\Lambda\cap t^j\Lambda^\perp).
\end{equation}

\begin{lemma}\label{lem:deg}
$\deg\cE_\Lambda=-n$ for every lattice.
\end{lemma}

\begin{proof}
For $\Lambda=\C[t]^n$ we get $\cE=\cO(-1)^n$. If $\Lambda'\subset\Lambda$ has colength one, then $\Lambda^\perp\subset\Lambda'^\perp$ has colength one, so the degree is unchanged. Any two lattices are joined by such steps.
\end{proof}

A line with sections $t^a\C[t]$ at $0$ and $t^b\C[t^{-1}]$ at $\infty$ is $\cO(b-a)$.

\begin{proposition}\label{prop:bundle}
$\cE_{\Lambda_\m}\cong\bigoplus_{i\le\ell}(\cO(m_i-1)\oplus\cO(-m_i-1))\oplus\cO(-1)^{n-2\ell}$. The $\cO(-1)$-summands come from $p-\ell$ positive and $q-\ell$ negative coordinates.
\end{proposition}

\begin{proof}
The decomposition into planes and remaining coordinate lines is $h$-orthogonal, so everything splits.
\begin{itemize}
\item A coordinate line has $\Lambda=\C[t]e$ and $\Lambda^\perp=t^{-1}\C[t^{-1}]e$.
\item In a plane, with $u,w$ as above, we have $h(u,u)=h(w,w)=0$ and $h(u,w)=2$. For $\Lambda=\C[t]u\oplus t^m\C[t]w$ and $y=\sum(a_ju+b_jw)t^j$, we get $B(t^ju,y)=2\bar b_j$ and $B(t^jw,y)=2\bar a_j$. Hence $\Lambda^\perp=t^{m-1}\C[t^{-1}]u\oplus t^{-1}\C[t^{-1}]w$.
\end{itemize}
\end{proof}

\begin{proof}[Proof of Theorem~\ref{thmA}(iii)]
The splitting type of $\cE_\Lambda$ is an $\LGR$-invariant. By Proposition~\ref{prop:bundle} it recovers $\m$ on $\Lambda_\m$, and by Corollary~\ref{cor:realclass} every orbit contains some $\Lambda_\m$.
\end{proof}

%=====================================================================
\section{Closure orders}\label{sec:closure}
%=====================================================================

\subsection{Combinatorics}
\begin{lemma}\label{lem:chain}
Let $\m'\wle\m$ be partitions with at most $L$ parts. Then $\m$ can be transformed into $\m'$ by a finite sequence of the following moves, all intermediate partitions having at most $L$ parts:
\begin{enumerate}[label=\textup{(\alph*)}]
\item lower one part by one;
\item replace two parts $x\ge y+2$ by $x-1,\,y+1$, where $y\ge0$ (a part $0$ may become $1$).
\end{enumerate}
\end{lemma}

\begin{proof}
While $|\m|>|\m'|$, lower the last nonzero part of $\m$. For $j\ge\ell(\m)$ the partial sums of $\m$ drop to $|\m|-1\ge|\m'|\ge\sum_{i\le j}m'_i$; the others are unchanged. So $\m'\wle\m$ persists. Once $|\m|=|\m'|$ we have $\m'\trianglelefteq\m$ in dominance order. Dominance is generated by moves~(b) \cite{Brylawski}, \cite[I.1.16]{Mac}.

Lengths: moves (a) do not increase length beyond $\ell(\m)$. Moves (b) go down in dominance, and $\nu\trianglerighteq\nu'$ implies $\ell(\nu)\le\ell(\nu')$, so intermediate lengths are at most $\ell(\m')$.
\end{proof}

\begin{lemma}\label{lem:dom}
$\lambda_{\m'}\le\lambda_\m$ in dominance order iff $\m'\wle\m$. If $a,a'\in\Z^n$ are sorted with equal sums, then $a'\trianglerighteq a$ iff $\sum_k(a'_k+c)^+\ge\sum_k(a_k+c)^+$ for all $c\in\Z$.
\end{lemma}

\begin{proof}
The partial sums of $\lambda_\m=(\m,0,-\m^{\rm rev})$ over the first $j$ entries are $\sum_{i\le\min(j,n-j)}m_i$, by symmetry and total sum $0$. The second statement is \cite[4.B.1]{MOA} for integer vectors.
\end{proof}

\subsection{Symmetric orbits}

\begin{lemma}\label{lem:Kfam}
Let $N\gg0$ and $A\in\Hom(\cO^p,\cO^q)$. Put $\Lambda_A=\{x\in\cO^n:\ x_-\equiv Ax_+\bmod t^N\}$. Then $T(\Lambda_A)\cong\operatorname{im}(A\bmod t^N)$. In particular, for the matrices
\[
A_s=t^{N-a}(s+t),\qquad A_s=\begin{pmatrix}t^{N-a+1}&st^{N-a}\\0&t^{N-b-1}\end{pmatrix}\quad(a\ge b+2),
\]
placed in one, resp.\ two, coordinate blocks (and diagonal $t^{N-m_i}$ in the others), $T(\Lambda_{A_s})$ has the parts $a$, resp.\ $a,b$, for $s\ne0$, and $a-1$, resp.\ $a-1,b+1$, for $s=0$.
\end{lemma}

\begin{proof}
We have $\Lambda'_+=\cO^p$ and $\Lambda_+=\ker(A\bmod t^N)$, so $T=\cO^p/\ker\cong\operatorname{im}$. For the second family with $s\ne0$, the minimal valuation of an entry is $N-a$ and $\operatorname{val}\det=2N-a-b$. So the Smith invariants are $(N-a,N-b)$, and the image is $\cO/t^a\oplus\cO/t^b$. Finally, $t^N\cO^n\subset\Lambda_A\subset\cO^n$, so $\Lambda_A$ is determined by the graph of $A\bmod t^N$ in $(\cO/t^N)^n$; as $A$ varies algebraically, so does $\Lambda_A$ in this finite stage of $\Gr$.
\end{proof}

\subsection{Real orbits}

\begin{lemma}[Raising a part]\label{lem:Rinc}
In one plane, let $M=\mu+1$ and $p_\varepsilon(t)=\varepsilon(\tfrac12+t+\dots+t^\mu)$ with $\varepsilon\in\R$. Then $\Lambda_\varepsilon=\C[t](u+p_\varepsilon w)\oplus t^M\C[t]w$ has type $(\mu)$ for $\varepsilon\ne0$ and type $(\mu+1)$ for $\varepsilon=0$.
\end{lemma}

\begin{proof}
For $p$ of degree $<M$ and $\Lambda=\C[t](u+pw)\oplus t^M\C[t]w$, the computation of Proposition~\ref{prop:bundle} gives:
\begin{itemize}
\item $y\in\Lambda^\perp$ iff $a_j=0$ for $j\ge M$ and $b_j=-\sum_r\bar p_ra_{j+r}$ for $j\ge0$;
\item an element $f(u+pw)+t^Mgw$ of $\Lambda$ lies in $\Lambda^\perp$ iff $f\in\C[t]_{<M}$ satisfies $(L+L^*)f=0$, where $L$ is multiplication by $p$ modulo $t^M$ (lower triangular Toeplitz).
\end{itemize}
Hence $h^0(\cE_\Lambda)=M-\rank(L+L^*)$. For $p_\varepsilon$ we get $L+L^*=\varepsilon\mathbf 1\mathbf 1^{\!\top}$, of rank one. By Lemma~\ref{lem:deg} the rank-two bundle has degree $-2$, so it is $\cO(\mu'-1)\oplus\cO(-\mu'-1)$ with $\mu'=h^0$. Thus $\mu'=\mu$ for $\varepsilon\ne0$, and $\mu'=M$ for $\varepsilon=0$.
\end{proof}

\begin{lemma}[Moving a box]\label{lem:Rtr}
In two planes, let $a\ge b\ge1$ and $s\in\C$. Then
\[
\Lambda_s=\C[t]u_1\oplus\C[t]u_2\oplus t^{a+1}\C[t]w_1\oplus\C[t](t^{b-1}w_2+st^aw_1)
\]
has type $(a,b)$ for $s\ne0$ and type $(a+1,b-1)$ for $s=0$.
\end{lemma}

\begin{proof}
At $s=0$ the lattice is $\Lambda_{(a+1,b-1)}$. Let $s\ne0$.
\begin{itemize}
\item $\Lambda^\perp$: $y=\sum\alpha_iu_i+\beta_iw_i$ lies in $\Lambda^\perp$ iff $\beta_i$ has exponents $\le-1$, $\alpha_1$ has exponents $\le a$, and the exponent $\ge b-1$ part of $\alpha_2$ is $-\bar s\,t^{b-1}\alpha_{1,a}$.
\item $\Lambda$: elements are $\alpha_i=f_i$, $\beta_1=t^a(tg+sh)$, $\beta_2=t^{b-1}h$, with $f_i,g,h\in\C[t]$.
\end{itemize}
Counting solutions of $x\in t^j\Lambda^\perp$ separately in $(f_1,f_2)$ and in $(g,h)$ gives
\[
h^0(\cE(j))=\bigl[(a+j)^++(b+j)^+\bigr]+\bigl[(j-a)^++(j-b)^+\bigr].
\]
For the second bracket, use $q=tg+sh$ with the single condition $q(0)=sh(0)$, and $a\ge b$. This is $h^0$ of $\cO(a-1)\oplus\cO(-a-1)\oplus\cO(b-1)\oplus\cO(-b-1)$ for every $j$. By Lemma~\ref{lem:dom} the splitting type is determined, and Theorem~\ref{thmA}(iii) gives the orbit.
\end{proof}

\begin{remark}[The families lie in one finite stage]\label{rem:stage}
In Lemmas~\ref{lem:Rinc} and~\ref{lem:Rtr} the generator matrix is polynomial in $t$, with determinant a nonzero constant times $t^M$, resp.\ $t^{a+b}$, independent of the parameter. By the adjugate, $t^M\C[t]^n\subset\Lambda\subset\C[t]^n$, resp.\ $t^{a+b}\C[t]^n\subset\Lambda\subset\C[t]^n$, for every value of the parameter. So each family lies in one finite stage of $\Gr$. There the image of $\Lambda$ in $\C[t]^n/t^N\C[t]^n$ has constant dimension and depends polynomially on the parameter, so the families are continuous, indeed algebraic, in that finite-dimensional Grassmannian. These lemmas give explicit degenerations witnessing the cover relations.
\end{remark}

\begin{proof}[Proof of Theorem~\ref{thmD}]
\emph{Symmetric orbits, $\subset$.} The map $\Lambda\mapsto(\Lambda,J\Lambda)$ is continuous $\Gr\to\Gr\times\Gr$. On $\KF\Lambda_\m$ it takes values in $\{\inv\le\lambda_\m\}$, which is closed. By Theorem~\ref{thm:A}(v) and Lemma~\ref{lem:dom}, the closure meets only orbits with $\m'\wle\m$.

\emph{Symmetric orbits, $\supset$.} By Lemma~\ref{lem:chain} it suffices to treat the moves (a) and (b). Lemma~\ref{lem:Kfam} gives algebraic families in one finite stage, constant in type off $s=0$, that realise them; their limits lie in the closure for the ind-Zariski, hence also for the ind-analytic, topology. The other blocks are fixed, and new parts use free coordinates, which exist because lengths stay at most $\min(p,q)$. The closure of an orbit is $\KF$-stable.

\emph{Real orbits, $\subset$ (classical topology).} Fix a stage $\Gr_N=\{t^N\cO^n\subset\Lambda\subset t^{-N}\cO^n\}$ and $j\in\Z$, and put $M=\max(N,N-1+j)$. Elements of $\Lambda\cap t^j\Lambda^\perp$ have exponents in $[-N,N-1+j]$. Let $L_\Lambda$ be the image of $\Lambda$ in the window of exponents $[-N,M]$; since $t^N\cO^n\subset\Lambda$, every vector of this window that is the truncation of an element of $\Lambda$ lies in $\Lambda$, and on each connected component of $\Gr_N$ the dimension of $L_\Lambda$ is constant. Then $h^0(\cE_\Lambda(j))$ is the dimension of the kernel of
\[
\varphi_\Lambda:L_\Lambda\to\C^{[N+j,M]\times n}\oplus\overline{(\Lambda/t^N\cO^n)}^{\,*},\qquad x\mapsto\bigl(x_{>N-1+j},\ z\mapsto B(t^jz,x)\bigr),
\]
because $x\in t^j\Lambda^\perp$ iff $B(t^jz,x)=0$ for all $z\in\Lambda$, and only $z$ modulo $t^N\cO^n$ matters for $x$ with exponents at most $N-1+j$. The source and target are continuous vector bundles of constant rank over a component of $\Gr_N$, and $\varphi_\Lambda$ depends continuously on $\Lambda$ (anti-holomorphically in $z$, so not algebraically). The rank of $\varphi_\Lambda$ is lower semicontinuous, so \eqref{eq:h0} is upper semicontinuous in the classical topology. On the closure, $h^0(\cE(j))\ge h^0(\cE_{\Lambda_\m}(j))$ for all $j$. By Lemmas~\ref{lem:deg} and~\ref{lem:dom}, the splitting type dominates that of $\Lambda_\m$, i.e.\ $\m\wle\m''$.

\emph{Real orbits, $\supset$.} Read Lemma~\ref{lem:chain} backwards, from $\m''$ down to $\m$: going from $\m$ up to $\m''$ raises parts and performs inverse moves (b), $(x-1,y+1)\mapsto(x,y)$ with $x-1\ge y+1$. These are Lemmas~\ref{lem:Rinc} and~\ref{lem:Rtr}, with $(a,b)=(x-1,y+1)$; by Remark~\ref{rem:stage} they are continuous families in one finite stage. They live in one or two $h$-orthogonal blocks, and $\cE$ splits accordingly.
\end{proof}

\begin{figure}[ht]
\centering
\begin{tikzpicture}[x=1cm,y=0.95cm,every node/.style={font=\small},
  pt/.style={draw,rounded corners=2pt,fill=white,inner sep=2.5pt,minimum width=1.1cm},
  lab/.style={font=\scriptsize,fill=white,inner sep=1pt}]
\node[pt] (e) at (0,0) {$\emptyset$};
\node[pt] (1) at (0,1) {$(1)$};
\node[pt] (11) at (0,2) {$(1,1)$};
\node[pt] (2) at (0,3) {$(2)$};
\node[pt] (21) at (0,4) {$(2,1)$};
\node[pt] (3) at (-1.2,5) {$(3)$};
\node[pt] (22) at (1.2,5) {$(2,2)$};
\node[pt] (31) at (0,6) {$(3,1)$};
\node[pt] (4) at (0,7) {$(4)$};
\draw (e)--node[lab,right]{a}(1); \draw (1)--node[lab,right]{a}(11);
\draw (11)--node[lab,right]{b}(2); \draw (2)--node[lab,right]{a}(21);
\draw (21)--node[lab,left]{b}(3); \draw (21)--node[lab,right]{a}(22);
\draw (3)--node[lab,left]{a}(31); \draw (22)--node[lab,right]{b}(31);
\draw (31)--node[lab,right]{b}(4);
\draw[-{Stealth},thick,blue!60!black] (-3.2,6.6)--(-3.2,0.4) node[midway,left,align=right,text width=2.6cm]{$\overline{\KF\Lambda_\m}$:\\ everything below $\m$\\ (Lemma~\ref{lem:Kfam})};
\draw[-{Stealth},thick,red!60!black] (3.2,0.4)--(3.2,6.6) node[midway,right,align=left,text width=2.6cm]{$\overline{\LGR\Lambda_\m}$:\\ everything above $\m$\\ (Lemmas~\ref{lem:Rinc}, \ref{lem:Rtr})};
\end{tikzpicture}
\caption{Hasse diagram of weak majorisation for partitions with at most two parts and $|\m|\le4$ (so $\min(p,q)\ge2$, e.g.\ $\U(2,2)$). An edge labelled a or b is a move of Lemma~\ref{lem:chain}. Symmetric orbit closures go down the diagram, real orbit closures go up: affine Matsuki duality reverses the order. Note $(1,1)\prec_w(2)$: the real orbit of type $(2)$ lies in the closure of the real orbit of type $(1,1)$ (Table~\ref{tab:rtr}, first rows).}
\label{fig:hasse}
\end{figure}
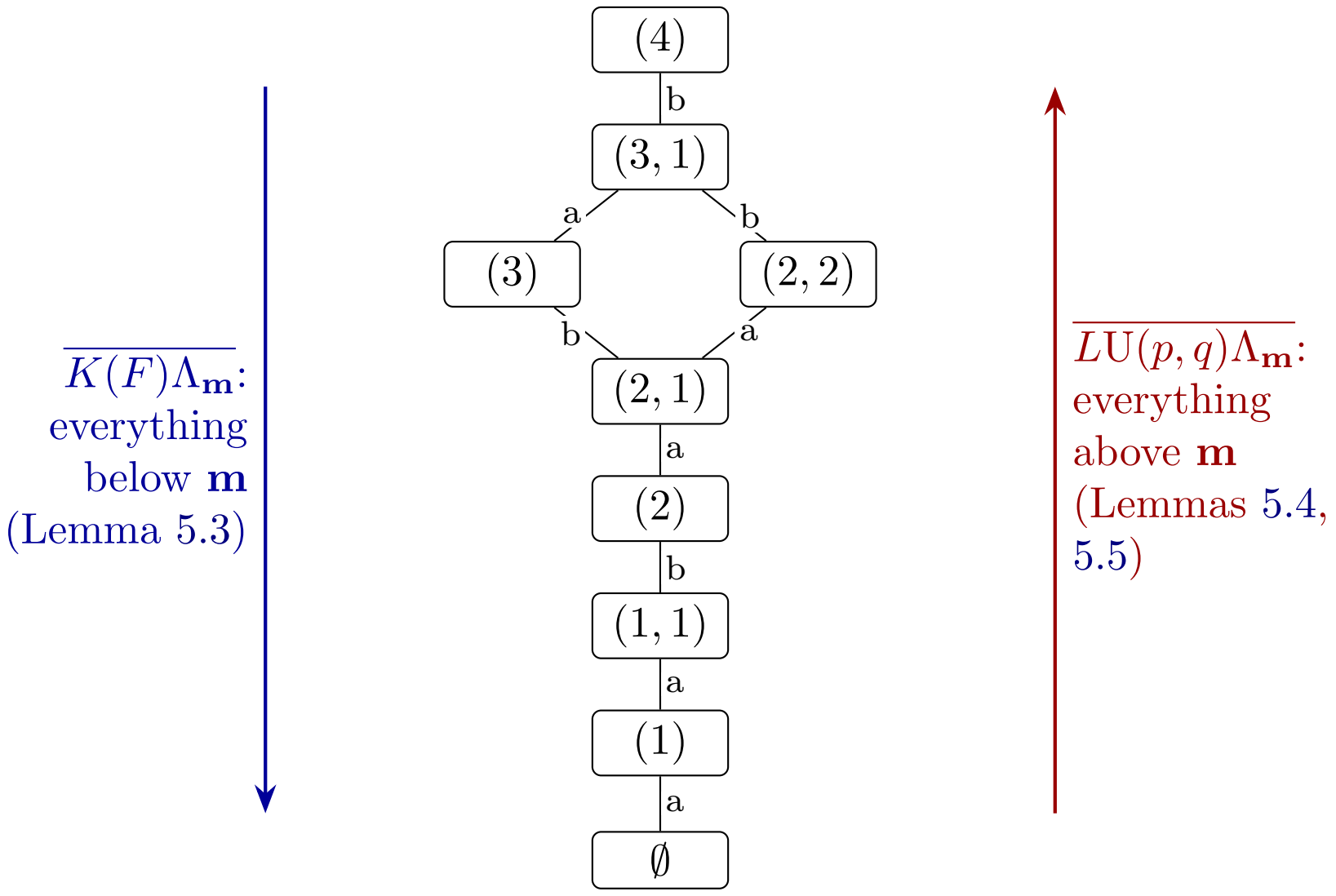

%=====================================================================
\section{Parahoric Matsuki duality}\label{sec:parahoric}
%=====================================================================

\subsection{Reduction to fibres}
Let $\bar\cP\subset G$ be a parabolic and $\cP=\{g\in G(\cO):g(0)\in\bar\cP\}$. Then
\[
\Fl_\cP=\{(\Lambda_0,\varphi):\ \varphi\in\Fl_{\bar\cP}(\Lambda_0/t\Lambda_0)\}
\]
fibres over $\Gr$. Put $Q_\m=\Lambda_\m/t\Lambda_\m$, and let $S_\m=\mathrm{Stab}_{\KF}(\Lambda_\m)$, $R_\m=\mathrm{Stab}_{\LGR}(\Lambda_\m)$ and $C_\m=\mathrm{Stab}_{\LKc}(\Lambda_\m)$, with images $\bar S_\m$, $\bar R_\m$, $\bar C_\m$ in $\GL(Q_\m)$.

\begin{lemma}\label{lem:reduce}
\begin{enumerate}[label=\textup{(\roman*)}]
\item \[
\KF\backslash\Fl_\cP=\bigsqcup_\m\bar S_\m\backslash\Fl_{\bar\cP}(Q_\m),\qquad \LGR\backslash\Fl_\cP=\bigsqcup_\m\bar R_\m\backslash\Fl_{\bar\cP}(Q_\m).
\]
\item For $x=(\Lambda_\m,\varphi)$,
\[
\KF x\cap\LGR x=\LKc\cdot\{(\Lambda_\m,\varphi'):\ \varphi'\in\bar S_\m\varphi\cap\bar R_\m\varphi\}.
\]
\end{enumerate}
\end{lemma}

\begin{proof}
(i) Move $\Lambda_0$ to the unique $\Lambda_\m$ in its orbit (Theorem~\ref{thmA}, Corollary~\ref{cor:realclass}); the residual group is the stabiliser.

(ii) If $gx=\gamma x$, then $g\Lambda_\m=\gamma\Lambda_\m\in\LKc\Lambda_\m$ by Theorem~\ref{thmA}(ii), say $=k\Lambda_\m$. Then $k^{-1}g\in S_\m$, $k^{-1}\gamma\in R_\m$, and $k^{-1}g\varphi=k^{-1}\gamma\varphi$.
\end{proof}

\subsection{The fibre groups}
Grade $Q_\m$ by weights:
\begin{itemize}
\item $u_i=e_i+f_i$ ($i\le\ell$) has weight $m_i$;
\item $w'_i=t^{m_i}(e_i-f_i)$ has weight $-m_i$;
\item $V_0=\la e_i,f_j:i,j>\ell\ra$ has weight $0$.
\end{itemize}
Write $U_\mu$, $W'_\mu$ for the spans of the $u_i$, $w'_i$ with $m_i=\mu$. Let $P^\pm$ be the parabolics of weight-nondecreasing, resp.\ nonincreasing, maps, with unipotent radicals $N^\pm$ and common Levi $L=\GL(V_0)\times\prod_\mu(\GL(U_\mu)\times\GL(W'_\mu))$. Identify $U_\mu\cong W'_\mu$ via $u_i\leftrightarrow w'_i$, and put
\[
L_K=\bigl(\GL(V_0\cap\Ep)\times\GL(V_0\cap\Em)\bigr)\times\prod_\mu\{(\alpha,\alpha)\},\qquad L_R=\U(V_0)\times\prod_\mu\{(a,a^{-*})\}.
\]

\begin{proposition}\label{prop:fibregroups}
$\bar S_\m=L_K\ltimes N^-$, $\bar R_\m=L_R\ltimes N^+$, and $\bar C_\m=L_K\cap L_R=\U(V_0\cap\Ep)\times\U(V_0\cap\Em)\times\prod_\mu\U(U_\mu)_\Delta$.
\end{proposition}

\begin{proof}
\emph{$\bar S_\m$.} By Lemma~\ref{lem:goursat}, $g=(g_+,g_-)\in S_\m$ iff
\begin{itemize}
\item $g_\pm\in\GL(\cO)$ preserve $\Lambda_{\m,\pm}=\cO E^0_\pm\oplus\bigoplus t^{m_i}\cO e_i$ (resp.\ $f_i$);
\item the blocks $A_{11}$, $B_{11}$ on $E^1_\pm=\la e_i\ra,\la f_i\ra$ agree on $T$.
\end{itemize}
The entries satisfy $(A_{11})_{ij},(B_{11})_{ij}\in t^{\max(0,m_i-m_j)}\cO$ and $(A_{11}-B_{11})_{ij}\in t^{m_i}\cO$.

Write $c=(A_{11}+B_{11})/2$ and expand $u_j\mapsto\sum c_{ij}u_i+\frac12(A_{11}-B_{11})_{ij}w_i+(\text{$E^0$-terms})$. Modulo $t\Lambda_\m$:
\begin{itemize}
\item $u_j\mapsto u_i$ with coefficient $c_{ij}(0)$, nonzero only if $m_i\le m_j$;
\item $u_j\mapsto w'_i$, $u_j\mapsto V_0$ and $V_0\mapsto w'_i$ have arbitrary coefficients;
\item $w'_j\mapsto w'_i$ with coefficient $(t^{m_j-m_i}c_{ij})(0)$, nonzero only if $m_i\ge m_j$, and equal to $c_{ij}(0)$ if $m_i=m_j$;
\item $w'_j\not\mapsto u_i,V_0$, because those terms lie in $t\Lambda_\m$.
\end{itemize}
So $\bar S_\m\subset P^-$ with Levi part in $L_K$.

\emph{$\bar S_\m\supset L_K\ltimes N^-$.} Write $g=(A,B)$ with $A\in\GL_p(F)$ on $\Ep(F)$ and $B\in\GL_q(F)$ on $\Em(F)$. If $A$ and $B$ have entries $\alpha$ and $\beta$ in position $(i,j)$ of the paired coordinates, then
\[
u_j\mapsto\tfrac{\alpha+\beta}2u_i+\tfrac{\alpha-\beta}2w_i,\qquad w_j\mapsto\tfrac{\alpha-\beta}2u_i+\tfrac{\alpha+\beta}2w_i .
\]
The following elements of $\KF$, equal to the identity except for the entries shown, preserve $\Lambda_\m$ (as do their inverses, obtained by $s\mapsto-s$) and induce on $Q_\m$ the elementary map indicated; the remaining induced terms lie in $t\Lambda_\m$.
\begin{itemize}
\item $u_j\mapsto u_j+su_i$ ($m_i<m_j$): $\alpha=\beta=s$. Then $w'_j\mapsto w'_j+st^{m_j-m_i}w'_i$.
\item $w'_j\mapsto w'_j+sw'_i$ ($m_i>m_j$): $\alpha=\beta=st^{m_i-m_j}$. Then $u_j\mapsto u_j+st^{m_i-m_j}u_i$.
\item $u_j\mapsto u_j+sw'_i$ (any $i,j$, including $i=j$): $\alpha=-\beta=st^{m_i}$, so that for $i=j$ the diagonal entries are $1\pm st^{m_i}$. Then $w'_j\mapsto w'_j+st^{m_i+m_j}u_i$.
\item $u_j\mapsto u_j+sv$ for $v=e_k\in V_0\cap\Ep$, resp.\ $v=f_k\in V_0\cap\Em$: the entry $s$ at $(k,j)$ of $A$, resp.\ $B$. Then $w'_j\mapsto w'_j\pm st^{m_j}v$.
\item $v\mapsto v\pm\frac s2w'_i$ for $v=e_k$, resp.\ $v=f_k$: the entry $st^{m_i}$ at $(i,k)$ of $A$, resp.\ $B$. Then $v\mapsto v\pm\frac s2w'_i+\frac s2t^{m_i}u_i$.
\item $L_K$: constants in $\GL(V_0\cap\Ep)\times\GL(V_0\cap\Em)$, and $A=B=\alpha$ constant on the coordinates $i$ with $m_i=\mu$.
\end{itemize}
These root subgroups exhaust the roots of $N^-$, and together with $L_K$ they generate $L_K\ltimes N^-$.

\emph{$\bar R_\m\subset P^+$.} One computes
\[
\Lambda_\m\cap t^j\Lambda_\m^\perp=\bigoplus_i\C[t]_{[0,m_i+j-1]}u_i\oplus\bigoplus_i\C[t]_{[m_i,j-1]}w_i\oplus\C[t]_{[0,j-1]}V_0 .
\]
Its image in $Q_\m$ is the weight filtration $F_{\ge1-j}$. These spaces are $R_\m$-stable, since $R_\m$ preserves $\Lambda_\m$ and $B$ and commutes with $t$.

\emph{Levi part of $\bar R_\m$.} Put $\Lambda=\Lambda_\m$, $A_j=\Lambda\cap t^j\Lambda^\perp$, so that $F_{\ge w}$ is the image of $A_{1-w}$ in $Q_\m$, and $\mathrm{gr}_w=F_{\ge w}/F_{>w}$. For each $w\in\Z$ the formula
\[
(\bar x,\bar y)\longmapsto B(x,t^{-w}y),\qquad x\in A_{1-w},\ y\in A_{1+w},
\]
defines a pairing $\mathrm{gr}_w\times\mathrm{gr}_{-w}\to\C$. Indeed, changing $x$ by an element $tz$ of $t\Lambda\cap A_{1-w}$ gives $B(z,t^{-w-1}y)=0$, since $t^{-w-1}y\in\Lambda^\perp$; changing $y$ by an element $tz'$ of $t\Lambda\cap A_{1+w}$ gives $B(t^{w-1}x,z')=0$, since $t^{w-1}x\in\Lambda^\perp$. For the higher-weight terms, $F_{>w}$ is the image of $A_{-w}$ and $B(A_{-w},t^{-w}\Lambda)=0$, and similarly $B(\Lambda,t^{-w}A_w)=0$. For $w=\mu>0$ this pairs $U_\mu$ with $W'_\mu$, with matrix $2I$ in the bases $(u_i)$, $(w'_i)$, since $B(u_i,t^{-\mu}w'_j)=h(u_i,w_j)=2\delta_{ij}$. For $w=0$ it is $h|_{V_0}$, of signature $(p-\ell,q-\ell)$. The pairings are $R_\m$-invariant, because elements of $R_\m$ preserve $B$ and $\Lambda$ and commute with $t$. Hence the graded action of $\gamma\in R_\m$ is of the form $(a,a^{-*})$ on $U_\mu\oplus W'_\mu$, and lies in $\U(V_0)$ on $\mathrm{gr}_0$. This also makes precise the form in Theorem~\ref{thmA}(iii): it is read from $F_{\ge0}/F_{>0}$, not from a splitting of $\cE_\Lambda$.

\emph{$\bar R_\m\supset L_R\ltimes N^+$.} Constants in $\U(p,q)$ preserving $\Lambda_\m$ give $L_R$. For the root subgroups we use loops $\exp X$, where $X$ is a Laurent polynomial matrix such that
\begin{enumerate}[label=(\alph*)]
\item $X(z)$ is $h$-skew-adjoint for $|z|=1$;
\item $X\Lambda_\m\subset\Lambda_\m$;
\item $X$ is nilpotent.
\end{enumerate}
Then $\exp(\pm X)$ are Laurent polynomial loops, $h$-unitary on $S^1$ by (a), so they lie in $\LGR$, and they preserve $\Lambda_\m$ by (b). We give $X$ on the basis vectors $u_i,w_i$ and $v\in V_0$ (zero on the others), with $\varepsilon=h(v,v)=\pm1$, together with the map induced on $Q_\m$:
\begin{itemize}
\item $W'\to U$, $i\ne j$: $Xw_j=sz^{-m_j}u_i$, $Xw_i=-\bar sz^{m_j}u_j$. Then $X^2=0$, and $w'_j\mapsto w'_j+su_i$, since $X(t^{m_i}w_i)\in t\Lambda_\m$.
\item $W'\to U$, $i=j$: $Xw_i=(sz^{-m_i}-\bar sz^{m_i})u_i$, $Xu_i=0$. Then $X^2=0$, and $w'_i\mapsto w'_i+su_i$, since $X(t^{m_i}w_i)=(s-\bar st^{2m_i})u_i$. On $|z|=1$ the coefficient $c=sz^{-m_i}-\bar sz^{m_i}$ satisfies $\bar c=-c$, so $h(Xw_i,w_i)+h(w_i,Xw_i)=2(c+\bar c)=0$.
\item $V_0\to U$: $Xv=su_i$, $Xw_i=-2\varepsilon\bar sv$. Then $X^3=0$, and $\exp X$ induces $v\mapsto v+su_i$.
\item $W'\to V_0$: $Xw_i=sz^{-m_i}v$, $Xv=-\frac\varepsilon2\bar sz^{m_i}u_i$. Then $X^3=0$, and $\exp X$ induces $w'_i\mapsto w'_i+sv$.
\item $U_\mu\to U_{\mu'}$ ($\mu=m_j<\mu'=m_i$): $Xu_j=su_i$, $Xw_i=-\bar sw_j$. Then $X^2=0$, and $u_j\mapsto u_j+su_i$.
\item $W'_{-\mu}\to W'_{-\mu'}$ ($\mu=m_i>\mu'=m_j$): $Xw_i=sz^{m_j-m_i}w_j$, $Xu_j=-\bar sz^{m_i-m_j}u_i$. Then $X^2=0$, and $w'_i\mapsto w'_i+sw'_j$.
\end{itemize}
For (a) we take $h$ linear in the first and conjugate-linear in the second variable, and use $h(u_i,w_i)=2$, $h(u_i,u_i)=h(w_i,w_i)=0$, $h(v,v)=\varepsilon$, $h(u_i,v)=h(w_i,v)=0$ and $\bar z=z^{-1}$ on $S^1$. The only pairings of basis vectors that can be non-zero give, on $|z|=1$:
\begin{align*}
W'\to U,\ i\ne j:&\quad h(Xw_j,w_i)+h(w_j,Xw_i)=2sz^{-m_j}-2s\bar z^{m_j}=0;\\
V_0\to U:&\quad h(Xv,w_i)+h(v,Xw_i)=2s-2\varepsilon^2s=0,\\
&\quad h(Xw_i,v)+h(w_i,Xv)=-2\varepsilon^2\bar s+2\bar s=0;\\
W'\to V_0:&\quad h(Xw_i,v)+h(w_i,Xv)=\varepsilon sz^{-m_i}-\varepsilon s\bar z^{m_i}=0;\\
U_\mu\to U_{\mu'}:&\quad h(Xu_j,w_i)+h(u_j,Xw_i)=2s-2s=0;\\
W'_{-\mu}\to W'_{-\mu'}:&\quad h(Xw_i,u_j)+h(w_i,Xu_j)=2sz^{m_j-m_i}-2s\bar z^{m_i-m_j}=0,
\end{align*}
and the diagonal case was treated above. Condition (b) and the induced map are read off from $X(t^{m_i}w_i)$, $Xu_j$ and $Xv$. These root subgroups exhaust the roots of $N^+$, and with $L_R$ they generate $L_R\ltimes N^+$. Appendix~\ref{app:roots} checks all these lifts, on both sides, for $\U(2,2)$.

\emph{$\bar C_\m$.} $\bar C_\m\subset\bar S_\m\cap\bar R_\m=L_K\cap L_R$, and this group is realised by constants in $K_c$ acting by the same unitary on $\la e_i\ra_{m_i=\mu}$ and $\la f_i\ra_{m_i=\mu}$.
\end{proof}

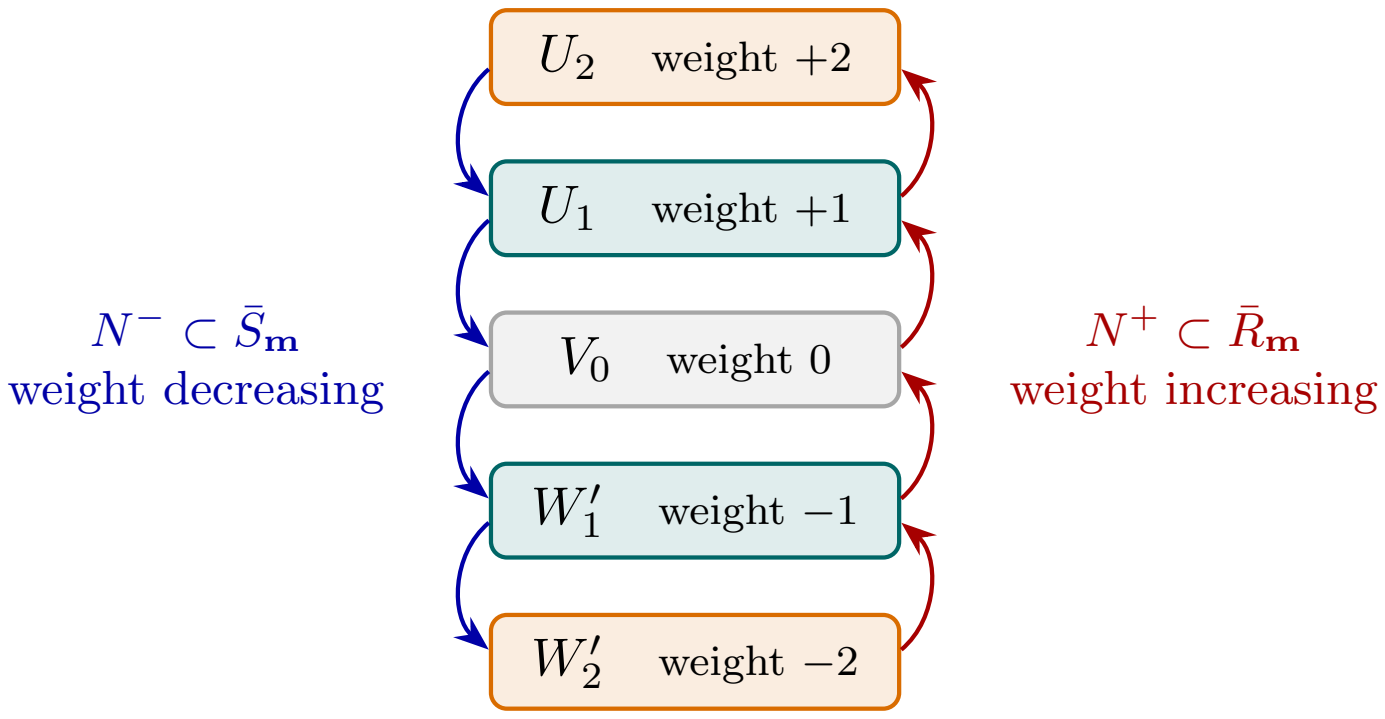
\begin{figure}[ht]
\centering
\begin{tikzpicture}[x=1cm,y=1.0cm,every node/.style={font=\small},
  sp/.style={draw,thick,rounded corners=3pt,minimum width=2.7cm,minimum height=0.62cm}]
\colorlet{cA}{orange!85!black}\colorlet{cB}{teal!80!black}
\node[sp,draw=cA,fill=cA!12] (U2) at (0,2) {$U_2$\quad{\scriptsize weight $+2$}};
\node[sp,draw=cB,fill=cB!12] (U1) at (0,1) {$U_1$\quad{\scriptsize weight $+1$}};
\node[sp,draw=gray!70,fill=gray!10] (V0) at (0,0) {$V_0$\quad{\scriptsize weight $0$}};
\node[sp,draw=cB,fill=cB!12] (W1) at (0,-1) {$W'_1$\quad{\scriptsize weight $-1$}};
\node[sp,draw=cA,fill=cA!12] (W2) at (0,-2) {$W'_2$\quad{\scriptsize weight $-2$}};
\foreach \a/\b in {U2/U1,U1/V0,V0/W1,W1/W2}
  \draw[-{Stealth},thick,blue!65!black] ($(\a.west)+(0,-0.08)$) to[bend right=50] ($(\b.west)+(0,0.08)$);
\foreach \a/\b in {W2/W1,W1/V0,V0/U1,U1/U2}
  \draw[-{Stealth},thick,red!65!black] ($(\a.east)+(0,0.08)$) to[bend right=50] ($(\b.east)+(0,-0.08)$);
\node[blue!65!black,align=center,font=\footnotesize] at (-3.3,0) {$N^-\subset\bar S_\m$\\ weight decreasing};
\node[red!65!black,align=center,font=\footnotesize] at (3.3,0) {$N^+\subset\bar R_\m$\\ weight increasing};
\end{tikzpicture}

\medskip
{\footnotesize
\renewcommand{\arraystretch}{1.15}
\begin{tabular}{@{}p{0.2\textwidth}p{0.36\textwidth}p{0.38\textwidth}@{}}
\toprule
& symmetric side $\bar S_\m=L_K\ltimes N^-$ & real side $\bar R_\m=L_R\ltimes N^+$\\
\midrule
Levi on coloured pairs $U_\mu\oplus W'_\mu$ & $(\alpha,\alpha)$, $\alpha\in\GL(U_\mu)$ & $(a,a^{-*})$, $a\in\GL(U_\mu)$\\
Levi on $V_0$ & $\GL(V_0\cap\Ep)\times\GL(V_0\cap\Em)$ & $\U(V_0)$, of signature $(p-\ell,q-\ell)$\\
root spaces & $U_\mu\to U_{\mu'}$ ($\mu'<\mu$); $U\to V_0$; $U\to W'$; $V_0\to W'$; $W'_\mu\to W'_{\mu'}$ ($\mu'>\mu$) & $W'\to U$ (including $W'_\mu\to U_\mu$); $W'\to V_0$; $V_0\to U$; $U_\mu\to U_{\mu'}$ ($\mu'>\mu$); $W'_\mu\to W'_{\mu'}$ ($\mu'<\mu$)\\
\bottomrule
\end{tabular}}
\caption{The graded space $Q_\m=\Lambda_\m/t\Lambda_\m$ for $\m=(2,1)$ with $V_0\ne0$, and the fibre groups of Proposition~\ref{prop:fibregroups}. Boxes of the same colour are the pairs $U_\mu$, $W'_\mu$ coupled by the Levi factors, as listed in the table. Blue arrows are root spaces of $N^-$ (weight decreasing), red arrows root spaces of $N^+$ (weight increasing); only the arrows between adjacent weights are drawn, and the table lists all root spaces. Explicit lifts of every root are given in the proof of Proposition~\ref{prop:fibregroups} and checked in Appendix~\ref{app:roots}.}
\label{fig:weights}
\end{figure}

\subsection{A Bia{\l}ynicki-Birula lemma}
\begin{lemma}\label{lem:BB}
Let $Q=\bigoplus Q_w$ be a graded vector space, $X$ a partial flag variety of $Q$, and $\delta(s)=s^w$ on $Q_w$. Let $P^\pm=L N^\pm$ be as above, and let $(L_K,L_R)$ be a Matsuki pair in $L$, i.e.\ $L_K=L^{\theta}$ and $L_R=L^{\eta}$ for commuting involutions with $\theta\eta$ a compact conjugation. Put $\bar S=L_KN^-$ and $\bar R=L_RN^+$. Then:
\begin{enumerate}[label=\textup{(\roman*)}]
\item $X^\delta=\bigsqcup_\alpha F_\alpha$ with each $F_\alpha$ an $L$-orbit (a product of partial flag varieties of the $Q_w$), and $X=\bigsqcup P^\pm F_\alpha$. The retractions $r^\pm:P^\pm F_\alpha\to F_\alpha$ have the $N^\pm$-orbits as fibres.
\item $\bar S$-orbits on $X$ correspond to $L_K$-orbits on $\bigsqcup F_\alpha$, and $\bar R$-orbits to $L_R$-orbits.
\item Finite Matsuki duality on each $F_\alpha$ induces a bijection $\bar S\backslash X\leftrightarrow\bar R\backslash X$. Corresponding orbits $\bar Sx$, $\bar Rx$, with $x$ in a Matsuki orbit of $F_\alpha$, satisfy $\bar Sx\cap\bar Rx=(L_K\cap L_R)x$.
\end{enumerate}
\end{lemma}

\begin{proof}
(i) This is standard for torus actions on flag varieties. For $y=pf$ with $p=ln\in P^+$, we have $\delta(s)y=(\delta p\delta^{-1})f\to lf$ as $s\to0$. If $lf=f$, then $y=(lnl^{-1})f\in N^+f$.

(ii) Since $N^-\subset\bar S$, every $\bar S$-orbit in $P^-F_\alpha$ meets $F_\alpha$, and $\bar Sy\cap F_\alpha=L_Kr^-(y)$ by equivariance of $r^-$. The same holds for $\bar R$.

(iii) Choose a Hermitian metric on $Q$ with the $Q_w$ orthogonal. Then $\delta|_{S^1}$ is unitary, $\delta|_{\R_{>0}}$ is the gradient flow of a moment map $\Phi$, and $\Phi$ is constant on each $F_\alpha$. A point of $P^-F_\alpha\cap P^+F_\alpha$ has both limits in $F_\alpha$, so it is fixed. Hence $\bar Sx\cap\bar Rx\subset F_\alpha$, and by (ii) it equals $L_Kx\cap L_Rx$, which is $(L_K\cap L_R)x$ by finite Matsuki duality \cite{Matsuki88}.
\end{proof}

\begin{proof}[Proof of Theorem~\ref{thmP}]
First let $\cP\subset G(\cO)$.
\begin{itemize}
\item By Proposition~\ref{prop:fibregroups} the fibre groups have the form of Lemma~\ref{lem:BB}.
\item $(L_K,L_R)$ is a Matsuki pair. On $V_0$ it is $(K',\U(p-\ell,q-\ell))$. On $\GL(U_\mu)\times\GL(W'_\mu)$ it is the pair of the swap $\theta$ and $\eta(a,b)=(b^{-*},a^{-*})$, with $\theta\eta(a,b)=(a^{-*},b^{-*})$ compact. This is the pair for the complex group $\GL_r(\C)$ viewed as a real group.
\item Lemma~\ref{lem:BB} gives the fibrewise bijection, and Lemma~\ref{lem:reduce} assembles it. Corresponding orbits meet in $\LKc\cdot(\bar C_\m\varphi)=\LKc x$.
\end{itemize}
For $\m=\emptyset$, $Q=\C^n$ has weight $0$, so $\bar S=K$, $\bar R=\U(p,q)$, and we obtain finite Matsuki duality on $G/\bar\cP$.

A general parahoric is conjugate under $G(F)$ to one in $G(\cO)$: every proper subset of the affine simple reflections of $\GL_n$ can be rotated by the length-zero element to omit $s_0$. For $\cP'=g\cP g^{-1}$, right translation $h\cP'\mapsto hg\cP$ is an isomorphism $\Fl_{\cP'}\cong\Fl_\cP$ commuting with the left actions.
\end{proof}

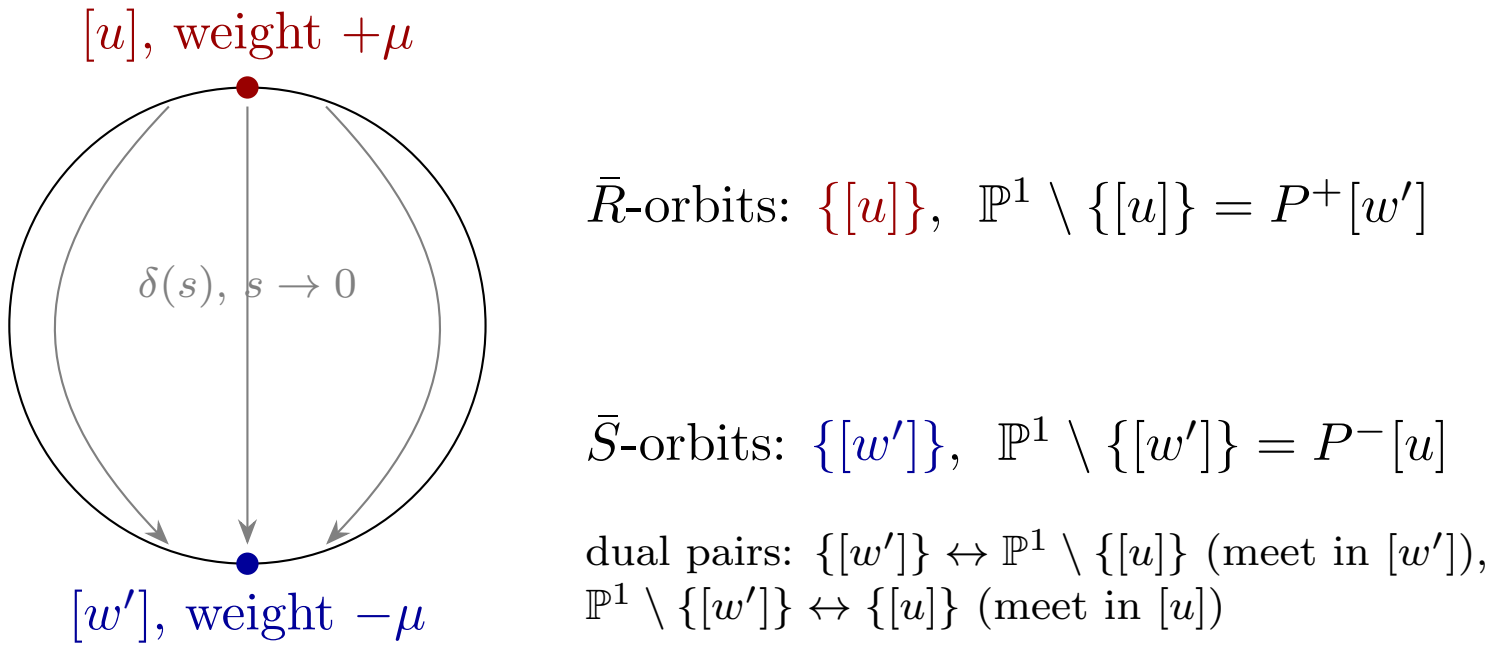
\begin{figure}[ht]
\centering
\begin{tikzpicture}[scale=1.05,every node/.style={font=\small}]
\draw (0,0) circle (1.5);
\foreach \x in {-0.9,0,0.9}{
  \draw[-{Stealth},gray] (\x*0.55,1.38) .. controls (\x*1.6,0.4) and (\x*1.6,-0.4) .. (\x*0.55,-1.38);}
\fill[red!60!black] (0,1.5) circle (2pt) node[above=1pt]{$[u]$, weight $+\mu$};
\fill[blue!60!black] (0,-1.5) circle (2pt) node[below=1pt]{$[w']$, weight $-\mu$};
\node[gray,font=\scriptsize] at (0,0.25) {$\delta(s)$, $s\to0$};
\node[align=left,anchor=west] at (2.0,0.75) {$\bar R$-orbits: \textcolor{red!60!black}{$\{[u]\}$},\ \ $\PP^1\setminus\{[u]\}=P^+[w']$};
\node[align=left,anchor=west] at (2.0,-0.75) {$\bar S$-orbits: \textcolor{blue!60!black}{$\{[w']\}$},\ \ $\PP^1\setminus\{[w']\}=P^-[u]$};
\node[align=left,anchor=west,font=\scriptsize] at (2.0,-1.6) {dual pairs: $\{[w']\}\leftrightarrow\PP^1\setminus\{[u]\}$ (meet in $[w']$),\\ $\PP^1\setminus\{[w']\}\leftrightarrow\{[u]\}$ (meet in $[u]$)};
\end{tikzpicture}
\caption{Lemma~\ref{lem:BB} for $\U(1,1)$ on the fibre $\PP(Q_{(\mu)})$ of the affine flag variety, $\mu\ge1$. The two fixed points of $\delta$ are the components $F_\alpha$; the $\bar R$-orbits are the attracting cells and the $\bar S$-orbits the repelling cells, and dual orbits meet exactly in a fixed point.}
\label{fig:BB}
\end{figure}

\begin{remark}
For $\cP=G(\cO)$ this recovers Theorem~\ref{thmA}(ii). For the Iwahori subgroup it gives an explicit form of \cite[Thm.~48]{CY} for $\U(p,q)$. For $\U(1,1)$ and $\m=(\mu)$, $\mu\ge1$, the fibre is $\PP(Q_\m)$:
\begin{itemize}
\item $\bar S$ has orbits $\{[w']\}$ and $\PP^1\setminus\{[w']\}$;
\item $\bar R$ has orbits $\{[u]\}$ and $\PP^1\setminus\{[u]\}$;
\item the point of each is dual to the open orbit of the other, and they meet in the fixed points $[w']$, resp.\ $[u]$.
\end{itemize}
See Figure~\ref{fig:BB}.
\end{remark}

\begin{remark}[Comparison with earlier work]\label{rem:clans}
The flow $\delta(s)$ of Lemma~\ref{lem:BB} is a finite-dimensional fibre calculation. The gradient flow on the affine Grassmannian and its limiting compact loop group orbits are due to Chen and Nadler \cite[Thms.~3.9, 9.1]{ChenNadler}, and for the Iwahori subgroup the correspondence and its compatibility with the spherical one are \cite[Prop.~47, Thm.~48]{CY}. Theorem~\ref{thmP} adds the explicit groups $\bar S_\m$, $\bar R_\m$ and the reduction to $(L_K,L_R)$; it proves an orbit bijection and an intersection formula, not a reversal of closure orders on $\Fl_\cP$.

For the Iwahori subgroup $\cI$, Tong \cite[Thm.~1.3]{Tong} parametrises $\KF\backslash\Fl_\cI$ by affine $(p,q)$-clans, using the orbit invariants and representatives of \cite[\S3]{Tong}. Lemmas~\ref{lem:reduce} and~\ref{lem:BB} parametrise the same set by triples $(\m,\alpha,\omega)$:
\begin{itemize}
\item $\m$ is the type of the first lattice $\Lambda_1$ of the flag;
\item $\alpha$ is the fixed-point component $F_\alpha$ of $\delta$ on the full flag variety of $Q_\m$, i.e.\ the sequence of weights of the successive quotients of the flag induced on $Q_\m$;
\item $\omega$ is an $L_K$-orbit on $F_\alpha=\mathrm{Fl}(V_0)\times\prod_\mu(\mathrm{Fl}(U_\mu)\times\mathrm{Fl}(W'_\mu))$, that is, a $\GL(V_0\cap\Ep)\times\GL(V_0\cap\Em)$-orbit on $\mathrm{Fl}(V_0)$, given by a finite $(p-\ell,q-\ell)$-clan, together with, for each $\mu$, the relative position in the symmetric group on $\dim U_\mu$ letters of the two flags in $U_\mu\cong W'_\mu$.
\end{itemize}
Forgetting $\Lambda_2,\dots,\Lambda_n$ maps the full-flag orbits onto $\KF\backslash\Gr$, hence clans onto partitions; the data lost are $\alpha$ and $\omega$. By Lemma~\ref{lem:goursat}, $\Lambda_1/((\Lambda_1\cap\Ep(F))\oplus(\Lambda_1\cap\Em(F)))\cong T(\Lambda_1)$, so Tong's invariant $(1;\mathbb N)$ \cite[Def.~3.1, Prop.~3.19]{Tong}, which counts the arcs of the clan passing over the first position, equals $|\m|$. A complete dictionary between clans and the triples $(\m,\alpha,\omega)$ is not needed here. For a partial flag the forgetful map from the full-flag orbit set is again surjective, and it forgets the part of $\alpha$ and $\omega$ that refines the partial flag.
\end{remark}

%=====================================================================
\section{The minuscule slice}\label{sec:slice}
%=====================================================================

$S_k=\{\Lambda_V\}$ is the $G(\cO)$-orbit of $t^\omega$, $\omega=(0^k,1^{n-k})$, and $g\Lambda_V=\Lambda_{g(0)V}$ for $g\in G(\cO)$. So $K$, $\U(p,q)$ and $K_c$ act on $S_k$ as on $\Gr_k(\C^n)$. Let
\[
V_{a,b,c}=\la e_1,\dots,e_a\ra\oplus\la f_1,\dots,f_b\ra\oplus\la e_{a+i}+f_{b+i}:i\le c\ra\in M(a,b,c).
\]

\begin{lemma}\label{lem:move}
If $a+c<p$ and $b\ge1$, the diagonal loop with $t^{-1}$ in the $e_{a+c+1}$-slot and $t$ in the $f_1$-slot lies in $\LKc$ and maps $\Lambda_{V_{a,b,c}}$ to $\Lambda_{V'}$ with $V'\in M(a+1,b-1,c)$.
\end{lemma}

\begin{proof}
On $S^1$ the loop $g$ is diagonal unitary, and it lies in $\KF$, so $g\in\LKc$. In coordinates,
\[
\Lambda_V=\bigoplus_{i\le a}\cO e_i\oplus\bigoplus_{j\le b}\cO f_j\oplus\bigoplus_{i\le c}\bigl(\cO(e_{a+i}+f_{b+i})\oplus t\cO(e_{a+i}-f_{b+i})\bigr)\oplus\bigoplus_{\text{other }e_i}t\cO e_i\oplus\bigoplus_{\text{other }f_j}t\cO f_j ,
\]
where $e_{a+c+1}$ is among the other $e_i$ because $a+c<p$, and $f_1$ is among the first $f_j$ because $b\ge1$; neither occurs in a glued plane. The loop $g$ changes only the two lines $t\cO e_{a+c+1}\mapsto\cO e_{a+c+1}$ and $\cO f_1\mapsto t\cO f_1$. Hence
\[
g\Lambda_V=\Lambda_{V'},\qquad V'=\la e_1,..,e_a,e_{a+c+1}\ra\oplus\la f_2,..,f_b\ra\oplus\la e_{a+i}+f_{b+i}:i\le c\ra,
\]
with equality, and $V'\in M(a+1,b-1,c)$.
\end{proof}

\begin{lemma}\label{lem:toLm}
$\Lambda_{V}\in\LKc\Lambda_{(1^c)}$ for $V\in M(a,b,c)$.
\end{lemma}

\begin{proof}
Take $V=V_{a,b,c}$. Then $\Lambda_V$ has factors $\cO$ or $t\cO$ on the free coordinates and $\cO u_i\oplus t\cO w_i$ on $c$ planes. A diagonal loop in $\LKc$ removes the factors $t$, and a permutation in $K_c$ finishes.
\end{proof}

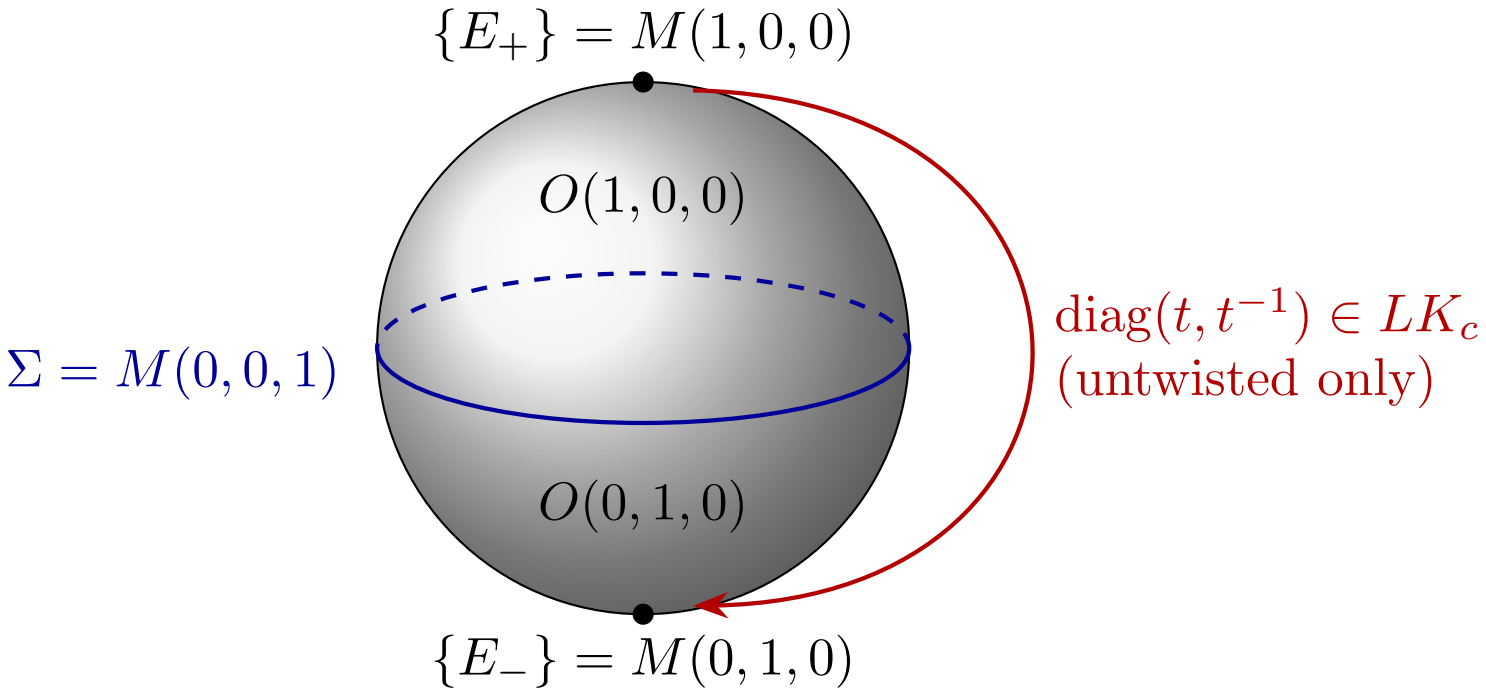
\begin{figure}[ht]
\centering
\begin{tikzpicture}[scale=1.1,every node/.style={font=\small}]
\shade[ball color=gray!12] (0,0) circle (1.6);
\draw (0,0) circle (1.6);
\draw[thick,blue!60!black] (-1.6,0) arc (180:360:1.6 and 0.45);
\draw[thick,dashed,blue!60!black] (1.6,0) arc (0:180:1.6 and 0.45);
\fill (0,1.6) circle (1.8pt) node[above]{$\{\Ep\}=M(1,0,0)$};
\fill (0,-1.6) circle (1.8pt) node[below]{$\{\Em\}=M(0,1,0)$};
\node at (0,0.9) {$O(1,0,0)$};
\node at (0,-0.95) {$O(0,1,0)$};
\node[blue!60!black,anchor=east] at (-1.7,-0.15) {$\Sigma=M(0,0,1)$};
\draw[-{Stealth},thick,red!70!black] (0.3,1.55) .. controls (3.0,1.5) and (3.0,-1.5) .. (0.3,-1.55);
\node[red!70!black,anchor=west,align=left] at (2.35,0) {$\mathrm{diag}(t,t^{-1})\in\LKc$\\ (untwisted only)};
\end{tikzpicture}
\caption{The minuscule slice $S_1=\PP^1$ for $\U(1,1)$. Untwisted: the base points of the two discs lie in one $\LKc$-orbit (the family $c=0$), and the circle $\Sigma$ is the family $c=1$. Twisted: $o(\Lambda_{\Ep})=0$ and $o(\Lambda_{\Em})=2$ (Lemma~\ref{lem:twinv}), so $\{\Ep\}$ and $\{\Em\}$ stay apart.}
\label{fig:sphere}
\end{figure}

\subsection{The twisted invariants}\label{subsec:tw}
Let $\epsilon=-1$ and $\theta\Lambda=\{Jx(-t):x\in\Lambda\}$. Put $D(t)=\mathrm{diag}(I_p,tI_q)$. Since $D(-t)=JD(t)$, the condition $g(t)=Jg(-t)J$ is equivalent to $D^{-1}gD$ having entries in $\C(\!(t^2)\!)$, so
\[
K^{\rm tw}(F)=D\,\GL_n(\C(\!(t^2)\!))\,D^{-1}.
\]
Multiplying lattices by $D^{-1}$ and passing to inverses identifies $K^{\rm tw}(F)\backslash\Gr$ with
\[
\GL_n(\C[\![t]\!])\backslash\GL_n(\C(\!(t)\!))/\GL_n(\C(\!(t^2)\!)).
\] Over finite fields of odd characteristic this double coset space is described by Jin \cite[Thm.~2.1]{Jin}, by block-diagonal representatives with blocks of size one or two; over $\C$ the corresponding normal forms, and their relation to Jin's theorem, are given in \cite[Rem.~61]{CY}. We use only the following invariants. They separate the finite orbits on $S_k$ (Theorem~\ref{thmF}(ii)); we make no claim that they are complete on the whole twisted affine Grassmannian.

For a $\theta$-stable lattice $N$ put
\[
o(N)=\dim N/(\cO\cdot N^\theta),
\]
and let $o(\Lambda)=o(\Lambda\cap\theta\Lambda)$. This number is finite. Indeed, $\theta$ is an involution of $N$ as a complex vector space, so $N=N^+\oplus N^-$ with $N^+=N^\theta$, and $\theta(tx)=-t\,\theta(x)$ shows that multiplication by $t$ exchanges $N^+$ and $N^-$. Hence $tN\subset\cO\cdot N^\theta$, and $N/\cO N^\theta$ is the quotient of $N/tN$ by the image of $N^\theta$. Equivalently, $o(N)$ is the dimension of the $(-1)$-eigenspace of the involution induced by $\theta$ on $N/tN$. On $\C[t^{\pm1}]^n$ let
\[
B^{\rm tw}(x,y)=\sum_i(-1)^ih(x_i,y_i)=\frac1{2\pi}\int h(x(z),y(-z))\,d\varphi .
\]

\begin{lemma}\label{lem:twinv}
\begin{enumerate}[label=\textup{(\roman*)}]
\item $\inv(\Lambda,\theta\Lambda)$ and $o(\Lambda)$ are $K^{\rm tw}(F)$-invariants.
\item $B^{\rm tw}$ is $L\U(p,q)^{\rm tw}$-invariant, and $B^{\rm tw}(tx,y)=-B^{\rm tw}(x,t^{-1}y)$. Hence, with $\Lambda^{\perp'}$ the $B^{\rm tw}$-orthogonal, the null dimension and the signature of $B^{\rm tw}$ on $W'(\Lambda)=\Lambda\cap t\Lambda^{\perp'}$ are $L\U(p,q)^{\rm tw}$-invariants.
\item For $V\in\kappa(r,s)$ with $d=k-r-s$: $\inv(\Lambda_V,\theta\Lambda_V)=\lambda_{(1^d)}$ and $o(\Lambda_V)=p-r+s$.
\item For $V\in O(a,b,c)$: $W'(\Lambda_V)=V\oplus tV^{\perp_h}$, and $B^{\rm tw}$ on it has signature
\[
(a+q-b-c,\ b+p-a-c,\ 2c)\quad\text{(positive, negative, null).}
\]
\end{enumerate}
\end{lemma}

\begin{proof}
(i) $g\in K^{\rm tw}(F)$ commutes with $\theta$, so $\theta(g\Lambda)=g\theta\Lambda$ and $(gN)^\theta=gN^\theta$.

(ii) $\gamma(-z)^*J\gamma(z)=J$ on $S^1$ gives invariance, and the sign comes from $(-1)^{i}=-(-1)^{i-1}$.

(iii) $\Lambda_V$ is stable under $t\mapsto-t$, so $\theta\Lambda_V=J\Lambda_V$, and Theorem~\ref{thm:A}(v) applies. Also $N=\Lambda_V\cap J\Lambda_V=\Lambda_+\oplus\Lambda_-$, and $\theta$ acts by $x_+(-t)$ and $-x_-(-t)$. After moving $V$ by $K$, both are sums of coordinate lines $\cO e_i$ or $t\cO e_i$, and $\cO f_j$ or $t\cO f_j$; there are $p-r$ lines $t\cO e_i$ and $s$ lines $\cO f_j$. In $N/tN$ the classes of $e_i$, $te_i$, $f_j$ and $tf_j$ have $\theta$-eigenvalues $+1$, $-1$, $-1$ and $+1$. By the description of $o$ above, $o(\Lambda_V)=(p-r)+s$.

(iv) $\Lambda_V^{\perp'}=V^{\perp_h}\oplus t^{-1}\C[t^{-1}]^n$, so $W'=V\oplus tV^{\perp_h}$, with form $h|_V\oplus(-h|_{V^{\perp_h}})$.
\end{proof}

For comparison, the untwisted form $B$ on $\Lambda_V\cap t\Lambda_V^\perp=V\oplus tV^{\perp_h}$ has signature $(p-c,q-c,2c)$, which is independent of $(a,b)$. This is the source of the fusion in the untwisted case.

\begin{proof}[Proof of Theorem~\ref{thmF}]
(i) For $V\in\kappa(r,s)$, $T(\Lambda_V)\cong\pi_+(V)/(V\cap\Ep)\cong\C^{k-r-s}$.
\begin{itemize}
\item The $\KF$-orbit meets $S_k$ in $\{d=c\}=\kappa^{(c)}$ by Theorem~\ref{thm:A}.
\item The null dimension $c(\Lambda)=\dim\Lambda\cap\Lambda^\perp$ is $\LGR$-invariant, and $\Lambda_V\cap\Lambda_V^\perp=V\cap V^{\perp_h}$. So the real orbit meets $S_k$ inside $O^{(c)}$, and equality follows from Witt's theorem and Lemma~\ref{lem:move}.
\item $\kappa^{(c)}\cap O^{(c)}=M^{(c)}$: if $W\in\kappa(r,s)\cap O(a',b',c)$ with $r+s=a'+b'$, then $r\le a'$ and $s\le b'$ force equality. The reverse inclusion follows from $K_c\subset\LKc$ and Lemma~\ref{lem:move}.
\item Duality and the global intersection follow from Lemma~\ref{lem:toLm} and Theorem~\ref{thmA}(ii).
\end{itemize}

(ii) $K\subset K^{\rm tw}(F)$ and $\U(p,q)\subset L\U(p,q)^{\rm tw}$. By Lemma~\ref{lem:twinv}, $(d,o)$ determines $(r,s)$ because $r+s=k-d$, and $(c,\text{signature})$ determines $(a,b)$. So the twisted orbits meet $S_k$ exactly in $\kappa(a,b)$, resp.\ $O(a,b,c)$, and their intersection there is $\kappa(a,b)\cap O(a,b,c)=M(a,b,c)=K_c\Lambda_V$.

For duality, write $\Lambda_{V_{a,b,c}}=u\,t^\nu\cO^n$ with $u\in\U(n)$ rotating the $c$ glued planes, $\nu\in\{0,1\}^n$, and $y=ut^\nu\in\LGc$. Since $y(-t)=y(t)D_\nu$ with $D_\nu=\mathrm{diag}((-1)^{\nu_i})$,
\[
y(t)^{-1}Jy(-t)J=t^{-\nu}(u^{-1}Ju)t^\nu D_\nu J .
\]
This equals $D_\nu$ off the planes and $\bigl(\begin{smallmatrix}0&t\\t^{-1}&0\end{smallmatrix}\bigr)$ on each plane, so \eqref{eq:CYcond} holds with $\epsilon=-1$. Theorem~\ref{thm:CY} applies, and $K_c\subset LK_c^{\rm tw}$ moves $V_{a,b,c}$ to any $V\in M(a,b,c)$.
\end{proof}

\subsection{Closure orders in the twisted case}\label{subsec:twclosure}
Theorem~\ref{thmD} is stated and proved for $\epsilon=1$ only. For $\epsilon=-1$ we prove the following partial results, which show where the involution $\theta$ changes the picture.

\begin{proposition}\label{prop:twclosure}
Let $\epsilon=-1$.
\begin{enumerate}[label=\textup{(\roman*)}]
\item If $K^{\rm tw}(F)\Lambda'\subset\overline{K^{\rm tw}(F)\Lambda}$, then $\inv(\Lambda',\theta\Lambda')\le\inv(\Lambda,\theta\Lambda)$ in dominance order.
\item If $L\U(p,q)^{\rm tw}\Lambda'$ lies in the closure of $L\U(p,q)^{\rm tw}\Lambda$ in the ind-analytic topology, then $\dim(\Lambda'\cap t^j\Lambda'^{\perp'})\ge\dim(\Lambda\cap t^j\Lambda^{\perp'})$ for all $j$.
\item The fixed locus $\Gr^\theta=\{\theta\Lambda=\Lambda\}=\{\inv(\Lambda,\theta\Lambda)=0\}$ is closed, and $o$ is locally constant on it. Hence if $\theta\Lambda=\Lambda$, every point of $\overline{K^{\rm tw}(F)\Lambda}\cap\Gr^\theta$ has the same value of $o$ as $\Lambda$.
\item Let $V,V'\in\Gr_k(\C^n)$. If $\kappa(a',b')\subset\overline{\kappa(a,b)}$ in $\Gr_k(\C^n)$, then $K^{\rm tw}(F)\Lambda_{V'}\subset\overline{K^{\rm tw}(F)\Lambda_V}$ for $V\in\kappa(a,b)$, $V'\in\kappa(a',b')$. Likewise, $O(a',b',c')\subset\overline{O(a,b,c)}$ implies the corresponding inclusion for the $L\U(p,q)^{\rm tw}$-orbits.
\end{enumerate}
\end{proposition}

\begin{proof}
(i) $\theta$ is an automorphism of the ind-variety $\Gr$, so $\Lambda\mapsto(\Lambda,\theta\Lambda)$ is continuous, and $\{\inv\le\lambda\}$ is closed. The invariant is constant on orbits by Lemma~\ref{lem:twinv}(i).

(ii) By Lemma~\ref{lem:twinv}(ii), $B^{\rm tw}$ is invariant and $B^{\rm tw}(t^jz,x)=\pm B^{\rm tw}(z,t^{-j}x)$, so $\Lambda\cap t^j\Lambda^{\perp'}$ is the kernel of $x\mapsto(x_{>N-1+j},\,z\mapsto B^{\rm tw}(t^jz,x))$ on a finite window, exactly as in the proof of Theorem~\ref{thmD}. Its dimension is therefore upper semicontinuous in the classical topology, and it is constant on orbits.

(iii) $\Gr^\theta$ is the fixed set of a continuous involution, hence closed. By (i) applied with $\lambda=0$, which is the least dominant coweight of sum $0$, it is also $\{\inv(\Lambda,\theta\Lambda)=0\}$. For $\Lambda\in\Gr^\theta$, $\theta$ induces an involution of the fibre $\Lambda/t\Lambda$ of the tautological bundle of rank $n$, depending continuously on $\Lambda$. Its trace is a continuous integer-valued function, hence locally constant, and $o(\Lambda)=(n-\operatorname{tr})/2$ by the description of $o$ in Section~\ref{subsec:tw}. Since $o$ is constant on $K^{\rm tw}(F)\Lambda$, every limit point in $\Gr^\theta$ has the same value.

(iv) $S_k$ is closed in $\Gr$, and $V\mapsto\Lambda_V$ is a homeomorphism $\Gr_k(\C^n)\to S_k$, equivariant for $K\subset K^{\rm tw}(F)$ and $\U(p,q)\subset L\U(p,q)^{\rm tw}$. By Theorem~\ref{thmF}(ii), $K^{\rm tw}(F)\Lambda_V$ contains $\{\Lambda_W:W\in\kappa(a,b)\}$, so its closure contains $\Lambda_{V'}$, and hence the orbit of $\Lambda_{V'}$. The real case is the same.
\end{proof}

\begin{remark}[What changes in the twisted case]\label{rem:twclosure}
In the untwisted case both orbit sets are indexed by partitions, and the closure orders are determined by the semicontinuous invariants alone. In the twisted case this fails, because of the discrete invariant $o$. For $\U(1,1)$ the lattices $\Lambda_{\Ep}$ and $\Lambda_{\Em}$ are both $\theta$-stable, with $o=0$ and $o=2$ (Figure~\ref{fig:sphere}). By Proposition~\ref{prop:twclosure}(i) and~(iii), neither twisted symmetric orbit lies in the closure of the other, although $\inv(\Lambda,\theta\Lambda)=0$ for both; in the untwisted case the two lattices lie in one $\KF$-orbit. By (iv) and Matsuki's theorem \cite{Matsuki88}, for the orbits through $S_k$ the twisted closure relations contain the finite closure relations of $K$ and of $\U(p,q)$ on $\Gr_k(\C^n)$, which finite Matsuki duality reverses. A description of the twisted closure orders on all of $\Gr$, analogous to Theorem~\ref{thmD}, is not given here.
\end{remark}

%=====================================================================
\section{Hulls and the loop symmetry}\label{sec:hulls}
%=====================================================================

\begin{proof}[Proof of Theorem~\ref{thmE}]
The description of $M^{(c)}$ is Theorem~\ref{thmF}(i) together with \ref{F1}: $b=k-c-a\ge0$, $a+c\le p$ and $b+c\le q$.

(i) By Definition~\ref{def:holtype}, $M(a,b,c)$ is of holomorphic type iff $b=0$ and $a+c=p$, or $a=0$ and $b+c=q$. With $b=k-c-a$, the first condition means $a=p-c$ and $k=p$, and the second means $a=0$ and $k=q$. If $k=p$, then $a=p-c$ is the upper end of the interval, and it is admissible since $\max(0,p-q)\le p-c$ is $c\le q$; the interval contains a second point iff $\max(0,p-q)\le p-c-1$, i.e.\ iff $c<\min(p,q)$. The case $k=q$ is symmetric. If $k=p=q$, the interval is $[0,p-c]$, both ends are of holomorphic type, and an interior point exists iff $p-c\ge2$.

(ii) For $c\ge1$, an orbit of holomorphic type carries non-constant germs (matrix entries in the chart of (iii)), and any other orbit carries only constants \cite[Thms.~D, F]{UllahAnnali}. Combine this with (i) and Theorem~\ref{thmF}(i). If $k=p$, $c<\min(p,q)$ and $p=q=c+1$ fails, then $M(p-c-1,1,c)$ is admissible and not of holomorphic type, and Lemma~\ref{lem:move} maps it to $M(p-c,0,c)$ by a loop in $\LKc$. The twisted statement is Theorem~\ref{thmF}(ii).

(iii) For the graph $W$ of $\Phi:\Ep\to\Em$ we have $W\cap\Ep=\ker\Phi$ and $\pi_+(W)=\Ep$, so $T(\Lambda_W)\cong\Ep/\ker\Phi$ is killed by $t$ and has partition $(1^{\rank\Phi})$. So $\ell(T(\Lambda_W))=\rank\Phi$, and by Theorem~\ref{thm:A} the chart meets $\KF\Lambda_{(1^{c'})}$ in $\{\rank\Phi=c'\}$. The hull assertions are \cite[Thm.~6.7]{UllahAnnali} and \cite[Prop.~6.8]{UllahAnnali}; for the polynomial hull see \cite[Thm.~2.4]{KZ03}. For $k=q$ exchange the roles of $\Ep$ and $\Em$.
\end{proof}

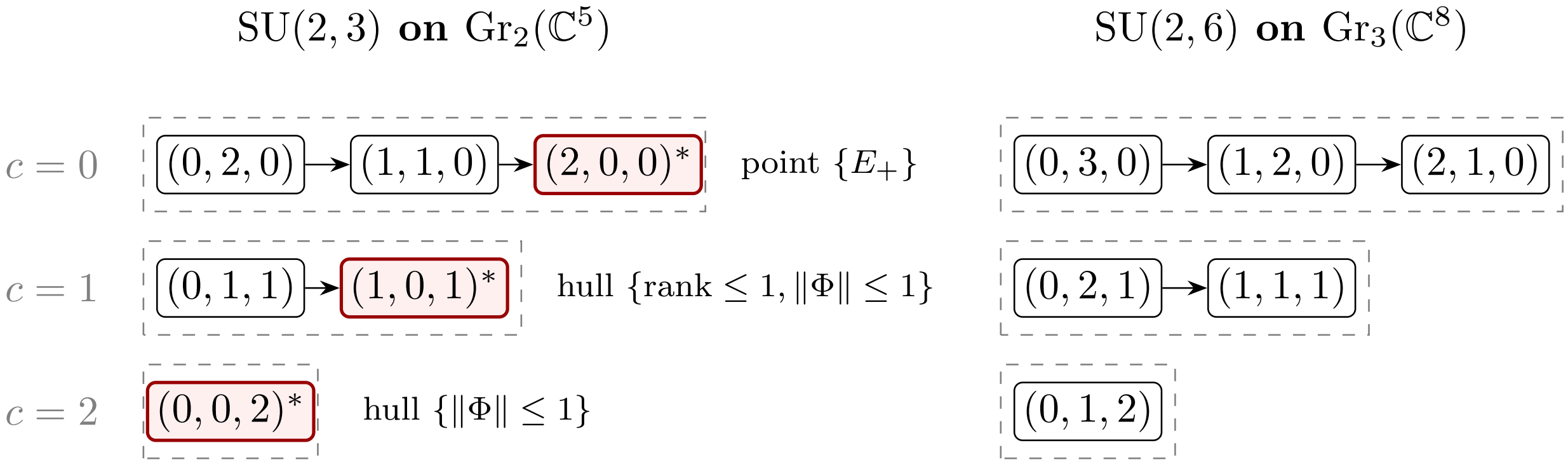
\begin{figure}[ht]
\centering
\resizebox{\linewidth}{!}{%
\begin{tikzpicture}[x=1.65cm,y=1.05cm,every node/.style={font=\small},
  o/.style={draw,rounded corners=2pt,fill=white,inner sep=2pt},
  h/.style={draw=red!60!black,thick,rounded corners=2pt,fill=red!6,inner sep=2pt}]
\node[font=\small\bfseries] at (1,3.1) {$\SU(2,3)$ on $\Gr_2(\C^5)$};
\foreach \c/\y in {0/2,1/1,2/0}{\node[gray,anchor=east] at (-0.6,\y) {$c=\c$};}
\node[o] (a) at (0,2) {$(0,2,0)$}; \node[o] (b) at (1,2) {$(1,1,0)$}; \node[h] (c) at (2,2) {$(2,0,0)^\ast$};
\node[o] (d) at (0,1) {$(0,1,1)$}; \node[h] (e) at (1,1) {$(1,0,1)^\ast$};
\node[h] (f) at (0,0) {$(0,0,2)^\ast$};
\draw[-{Stealth}] (a)--(b); \draw[-{Stealth}] (b)--(c); \draw[-{Stealth}] (d)--(e);
\foreach \y/\l/\r in {2/-0.45/2.45,1/-0.45/1.5,0/-0.45/0.45}
  \draw[dashed,gray] (\l,\y-0.38) rectangle (\r,\y+0.38);
\node[font=\scriptsize,align=left,anchor=west] at (2.55,2) {point $\{\Ep\}$};
\node[font=\scriptsize,align=left,anchor=west] at (1.6,1) {hull $\{\rank\le1,\|\Phi\|\le1\}$};
\node[font=\scriptsize,align=left,anchor=west] at (0.6,0) {hull $\{\|\Phi\|\le1\}$};
\begin{scope}[xshift=7.3cm]
\node[font=\small\bfseries] at (1,3.1) {$\SU(2,6)$ on $\Gr_3(\C^8)$};
\node[o] (A) at (0,2) {$(0,3,0)$}; \node[o] (B) at (1,2) {$(1,2,0)$}; \node[o] (C) at (2,2) {$(2,1,0)$};
\node[o] (D) at (0,1) {$(0,2,1)$}; \node[o] (E) at (1,1) {$(1,1,1)$};
\node[o] (F) at (0,0) {$(0,1,2)$};
\draw[-{Stealth}] (A)--(B); \draw[-{Stealth}] (B)--(C); \draw[-{Stealth}] (D)--(E);
\foreach \y/\l/\r in {2/-0.45/2.45,1/-0.45/1.45,0/-0.45/0.45}
  \draw[dashed,gray] (\l,\y-0.38) rectangle (\r,\y+0.38);
\end{scope}
\end{tikzpicture}}
\caption{Untwisted loop families $M^{(c)}$, drawn as dashed boxes, of the Matsuki orbits $M(a,b,c)$. Arrows are the loop steps of Lemma~\ref{lem:move}, which raise $a$. Orbits of holomorphic type (Definition~\ref{def:holtype}) are marked $\ast$, including the point orbit $\{\Ep\}$ for $c=0$; a holomorphic hull is indicated (for $(0,0,2)$, the isometries $\Ep\to\Em$, it is the closed matrix ball, cf.\ \cite[Ex.~12.3]{UllahAnnali}). Unmarked orbits carry only constant germs. For $\SU(2,6)$ on $\Gr_3(\C^8)$ we have $k\notin\{p,q\}$, so no member is of holomorphic type. In the twisted case every node is its own family.}
\label{fig:families}
\end{figure}

On the minuscule slice both loop orbits through $\Lambda_V$ are determined by one number $c$. On the symmetric side $T(\Lambda_V)\cong\C^c$ has partition $(1^c)$. On the real side $\Lambda_V\in\LKc\Lambda_{(1^c)}$ (Lemma~\ref{lem:toLm}), and Proposition~\ref{prop:bundle} gives $h^0(\cE_{\Lambda_\m})=\sum_im_i=|\m|$, so $h^0(\cE_{\Lambda_V})=c$. Away from $S_k$ neither $\ell(T(\Lambda))$ nor $h^0(\cE_\Lambda)$ is a complete invariant: if $\min(p,q)\ge2$, the partitions $(3,1)$ and $(2,2)$ give different orbits on both sides with the same length and the same sum. The complete invariants are the whole torsion module and the whole splitting type (Theorem~\ref{thmA}). Thus, in the chart of Theorem~\ref{thmE}(iii) and outside the square full-rank case, the rank bound of the hull is the invariant of the symmetric loop orbit through the slice. Being of holomorphic type is extremality in the loop family (Theorem~\ref{thmE}(i)), and it is not a loop invariant because the loops do not preserve $S_k$ as a whole: the loop of Lemma~\ref{lem:move} maps one particular lattice of $S_k$ to another, but it maps $\Lambda_V$ out of $S_k$ as soon as $V$ has a vector with non-zero $e_{a+c+1}$-component, since $t^{-1}$ then appears. Figure~\ref{fig:families} shows the families in two examples of \cite{UllahAnnali}.

\subsection{Affine Matsuki intersections on fixed components}

\begin{lemma}\label{lem:prod}
Let $M_i\subset Z_i$ be compact and connected subsets of complex manifolds, and write $\cO(M)$ for the algebra of germs of holomorphic functions along $M$. Then $\cO(M_1\times M_2)=\C$ iff $\cO(M_1)=\cO(M_2)=\C$. If $\cO(M_1)=\C$, every germ along $M_1\times M_2$ is the pull-back of a germ along $M_2$.
\end{lemma}

\begin{proof}
By compactness, a connected neighbourhood contains $U_1\times U_2$ with $U_i\supset M_i$ connected. If $\cO(M_1)=\C$, then $f(\cdot,y)$ is constant for each $y$.
\end{proof}

\begin{lemma}\label{lem:complexfactor}
Let $\GL_r$ act diagonally on $Y=\Gr_a(\C^r)\times\Gr_b(\C^r)$, and $\GL_r(\C)$ by $(g,g^{-*})$. Let $M$ be a Matsuki orbit.
\begin{enumerate}[label=\textup{(\roman*)}]
\item If $Y$ is a point, then $\cO(M)=\C$ and $M=Y$ is its own holomorphic hull.
\item If $Y$ has positive dimension, $a+b=r$ and $M$ lies in the open $\GL_r$-orbit $Y^\circ=\{A\cap B=0\}$, then $0<a<r$ and $M=\{(A,A^\perp)\}\cong\U(r)/(\U(a)\times\U(r-a))$. It is a maximal totally real submanifold, it carries non-constant germs, and it is a holomorphic hull of itself in $Y$.
\item In all other cases with $Y$ of positive dimension, every holomorphic function on a connected neighbourhood of $M$ is constant.
\end{enumerate}
\end{lemma}

\begin{proof}
The $\GL_r$-orbits are $\{\dim A\cap B=j\}$. The locus $\{\dim A\cap B\ge j\}$ has codimension $j(r-a-b+j)$, by \cite[Lemma~6.1]{UllahAnnali}. This equals $1$ only for $j=1$, $a+b=r$. Stabilisers of pairs of subspaces are the unit groups of subalgebras, hence connected.

(i) is clear.

(iii) If one factor of $Y$ is a point, the other has positive dimension and is a single orbit, so $M=Y$ is a compact connected complex manifold of positive dimension, and the maximum principle applies. Otherwise both factors have positive dimension, and the assertion is \cite[Thm.~C(ii)]{UllahAnnali}, whose proof applies verbatim to connected reductive $K$: if $a+b\ne r$ there is no $K$-stable prime divisor, and if $a+b=r$ the divisor $\{A\cap B\ne0\}$ contains every non-open $K$-orbit.

(ii) If $a\in\{0,r\}$, then $b=r-a\in\{r,0\}$ and $Y$ is a point; so $0<a<r$. The closed $(g,g^{-*})$-orbit is $\{(A,A^\perp)\}$, it lies in $Y^\circ$, and its real dimension is $2a(r-a)=\dim_\C Y$; it is totally real since its tangent space at $(A,A^\perp)$ is $\{(X,-X^*)\}$ in $\Hom(A,A^\perp)\oplus\Hom(A^\perp,A)$. For $(A,B)\in Y^\circ$ let $P_{A,B}$ be the projection onto $A$ along $B$. The map
\[
Y^\circ\to\{P\in\mathrm{Mat}_r(\C):P^2=P,\ \operatorname{tr}P=a\},\qquad (A,B)\mapsto P_{A,B},
\]
is an algebraic isomorphism with inverse $P\mapsto(\operatorname{im}P,\ker P)$. The entries of $P_{A,B}$ are rational functions on $Y$, regular on $Y^\circ$: write $P$ in bases of $A$ and $B$ and invert the matrix formed by these bases. They are non-constant germs along $M$. The orbit $M$ corresponds to the Hermitian projections $P=P^*$.

Condition (H1) of Definition~\ref{def:hull} is immediate for the proposed hull $M$. For (H2), let $y\notin M$. If $y\in Y^\circ$, then $P_y$ is not Hermitian, so there is a vector $v\in\C^r$ with $v^*P_yv\notin\R$. The rational function
\[
f(A,B)=\frac1{v^*P_{A,B}v-v^*P_yv}
\]
is holomorphic near $M$, because $v^*Pv$ is real for Hermitian $P$, and it has a non-removable pole at $y$. If $y\notin Y^\circ$, let $s$ be the section of $\cO_Y(1,1)$ whose zero set is $Y\setminus Y^\circ$, and choose a section $\sigma$ with $\sigma(y)\ne0$, which exists by global generation. Then $\sigma/s$ is holomorphic near $M$ and has a pole at $y$. In both cases the germ is the restriction of a rational function $R$ on $Y$. If it agreed near $M$ with a holomorphic function $F$ on a connected open set containing $M$ and $y$, then $F-R$ would be a meromorphic function vanishing near $M$, hence identically zero, contradicting the pole at $y$. So (H2) holds. Gichev and Latypov \cite{GL01} show moreover that $M$ is polynomially convex in an equivariant affine embedding of $Y^\circ$.
\end{proof}

\begin{proof}[Proof of Theorem~\ref{thmH}]
By Theorem~\ref{thmP} and Lemma~\ref{lem:BB}, the intersection meets the fibre in $\bar C_\m x$ with $x\in F_\alpha$, and $F_\alpha$ is as stated. The group $\bar C_\m=\U(V_0\cap\Ep)\times\U(V_0\cap\Em)\times\prod\U(U_\mu)$ acts factorwise, and a Matsuki orbit of a product pair on a product is a product of Matsuki orbits.

(a) If $Y_0$ is a point there is nothing to prove. If $q-\ell=0$ (or $p-\ell=0$), the form on $V_0$ is definite, $\U(V_0)$ is compact and acts transitively on $Y_0$, so $M_0=Y_0$ and the maximum principle applies. Otherwise $V_0$ has signature $(p-\ell,q-\ell)$ with both entries positive and $0<k_0<\dim V_0$, which is the setting of \cite{UllahAnnali}.

(b) is Lemma~\ref{lem:complexfactor}, since under $u_i\leftrightarrow w'_i$ the group $L_K$ acts diagonally and $L_R$ by $(g,g^{-*})$. (c) follows from Lemma~\ref{lem:prod}.

(d) Write $F_\alpha=\prod_iY_i$, $M'=\prod_iM_i$, and let $H_i\subset Y_i$ be the proposed factor hull. By Lemma~\ref{lem:prod}, every germ along $M'$ is independent of the variables of the factors with constant germs, and so extends in those variables to the whole $Y_i$. Among the other factors, every $M_\mu$ satisfies $H_\mu=M_\mu$ by Lemma~\ref{lem:complexfactor}. If $M_0$ is a point of a positive-dimensional Grassmannian, or is the square full-rank orbit of \cite[Prop.~6.8]{UllahAnnali}, then $H_0=M_0$ and no extension in this variable is needed.

The remaining case is $H_0=\{\rank\Phi\le c_0,\ \|\Phi\|\le1\}$ in the matrix chart of $Y_0$. Let $M_*$ be the product of the remaining factors with non-constant germs, and represent the germ by a holomorphic function $f(\Phi,y)$ on a product neighbourhood $U_0\times U_*$ of $M_0\times M_*$; shrink $U_*$ to a relatively compact neighbourhood of $M_*$. In the proof of \cite[Thm.~6.7]{UllahAnnali} choose the compact set $L$ in the matrix chart independently of $y$. The $K_0$-isotypic projections $f_\delta(\Phi,y)$ are given by integrals over the compact group, so they are holomorphic in $y$; for fixed $y$ they are polynomials in $\Phi$, and by finite-dimensional polynomial interpolation on $U_0$ their coefficients are holomorphic in $y$. If $e_\delta$ is the degree and $d_\delta$ the dimension of the corresponding representation, the estimates of \cite{UllahAnnali} give, for some $0<s<1$ and a fixed neighbourhood $U_H$ of $H_0$,
\[
\sup_{\Phi\in U_H}|f_\delta(\Phi,y)|\le s^{e_\delta}d_\delta^2\,C,\qquad C=\sup_{(\Phi,y)\in L\times U_*}|f(\Phi,y)|<\infty .
\]
The polynomial bound of \cite{UllahAnnali} on the sum of the $d_\delta^2$ in each degree gives normal convergence of $\sum_\delta f_\delta$ on $U_H\times U_*$. The limit is holomorphic and agrees with $f$ near $M_0\times M_*$, as in \cite{UllahAnnali}. This proves (H1) for the product of the $H_i$.

For (H2), let $y=(y_i)\notin\prod_iH_i$. Then $y_j\notin H_j$ for some $j$, and $j$ is not a factor with constant germs, since there $H_j=Y_j$. In each remaining case there is a rational function $R_j$ on $Y_j$ which is holomorphic near $M_j$ and has a genuine pole at $y_j$:
\begin{itemize}
\item for a factor $M_\mu$, by the proof of Lemma~\ref{lem:complexfactor}(ii);
\item for $M_0$ of holomorphic type, by the reciprocal-minor, reciprocal-linear-function, determinant and Pl\"ucker-coordinate arguments in the proofs of \cite[Thm.~6.7, Prop.~6.8]{UllahAnnali};
\item for a point orbit $M_0=\{x\}$, as $\sigma/s$ for two sections of a very ample line bundle with $s(y_0)=0\ne s(x)$ and $\sigma(y_0)\ne0$.
\end{itemize}
The pull-back $R_j\circ\mathrm{pr}_j$ is rational on $F_\alpha$, holomorphic near $M'$, and has a pole at $y$. If it extended holomorphically to a connected open set containing $M'$ and $y$, the identity theorem for meromorphic functions would give a contradiction. So the product of the $H_i$ is a holomorphic hull of $M'$ in $F_\alpha$ in the sense of Definition~\ref{def:hull}.
\end{proof}

%=====================================================================
\section{Examples}\label{sec:examples}
%=====================================================================

\begin{example}[$\U(1,1)$]
Here $\KF\backslash\Gr\cong\LGR\backslash\Gr\cong\Z_{\ge0}$.
\begin{itemize}
\item $\overline{\KF\Lambda_{(\mu)}}=\bigsqcup_{\mu'\le\mu}$ and $\overline{\LGR\Lambda_{(\mu)}}=\bigsqcup_{\mu''\ge\mu}$.
\item $\cE(1)\cong\cO(\mu)\oplus\cO(-\mu)$, which is the list of \cite[\S6.3.1]{CY} for our real form.
\item On $S_1=\PP^1$: the untwisted loop $\mathrm{diag}(t,t^{-1})$ exchanges $\{\Ep\}$ and $\{\Em\}$, while the twisted loop orbits keep them apart, since $o=0$ for $\Ep$ and $o=2$ for $\Em$.
\end{itemize}
\end{example}

\begin{example}[$\SU(2,2)$ on $\Gr_2(\C^4)$ and $\SU(2,6)$ on $\Gr_3(\C^8)$]
The untwisted loop families of the orbits of \cite[Tables 1, 2]{UllahAnnali} are as follows ($\ast$ = holomorphic type).
\begin{center}\small
\begin{tabular}{@{}lll@{}}
\toprule
& $\SU(2,2)$, $\Gr_2(\C^4)$ & $\SU(2,6)$, $\Gr_3(\C^8)$\\
\midrule
$c=0$ & $(2,0,0)^\ast,(1,1,0),(0,2,0)^\ast$ & $(2,1,0),(1,2,0),(0,3,0)$\\
$c=1$ & $(1,0,1)^\ast,(0,1,1)^\ast$ & $(1,1,1),(0,2,1)$\\
$c=2$ & $(0,0,2)^\ast$ & $(0,1,2)$\\
\bottomrule
\end{tabular}
\end{center}
For $\SU(2,2)$ we have $k=p=q=2$. The point orbits $\{\Ep\}=M(2,0,0)$ and $\{\Em\}=M(0,2,0)$ are of holomorphic type, and so is $M(0,0,2)=\U(2)$ in the chart of graphs, which is its own holomorphic hull \cite[Prop.~6.8]{UllahAnnali}. For $c=1$ both members are of holomorphic type, as Theorem~\ref{thmE}(i) predicts since $p-c=1$. For $\SU(2,6)$ on $\Gr_3(\C^8)$ no member is of holomorphic type. In the twisted case every entry is its own family.
\end{example}

\begin{example}[Holomorphic type next to constants]
For $\SU(2,3)$ on $\Gr_2(\C^5)$, the loop with $t^{-1}$ in the $e_2$-slot and $t$ in the $f_1$-slot maps $M(0,1,1)$, which has only constant germs, to $M(1,0,1)$, the rank-one partial isometries, with hull $\{\rank\le1,\|\Phi\|\le1\}$.
\end{example}

\begin{example}[A fibre factor of complex type]
Take $\m=(1,1)$ for $\U(2,2)$ and $k=2$. Then $Q_\m=U_1\oplus W'_1$ with $r=2$, and $F_\alpha=\Gr_1(U_1)\times\Gr_1(W'_1)=\PP^1\times\PP^1$. The Matsuki orbit over the open diagonal orbit is the anti-diagonal sphere $\{(A,A^\perp)\}$. It is totally real and its own hull, while the diagonal $\PP^1$ carries only constants.
\end{example}

%=====================================================================
\appendix
\section{Computations}\label{sec:verify}
%=====================================================================

The explicit lemmas of the paper were also checked by computer. Everything below is produced by the script \texttt{verify\_matsuki\_loop\_v2.py} (Python with \texttt{sympy} and \texttt{python-flint}); the script and its complete output are supplied as ancillary files with the arXiv version. All computations are exact: coefficients are Gaussian rationals, and a complex rank is computed as half the rank of the realified rational matrix. Real parameters are $\varepsilon\in\{\frac3{10},-\frac15,0\}$ and complex parameters $s\in\{\frac7{10},\frac{2i}5,0\}$.

\subsection{Computing splitting types}\label{app:method}
A lattice $\Lambda$ is given as the $\cO$-span of $n$ generators $g_1,\dots,g_n\in\C[t]^n$. Two bounds are certified from the generators: $\Lambda\subset t^{\rm lo}\cO^n$, where ${\rm lo}$ is the least exponent occurring, and $t^N\cO^n\subset\Lambda$, where $N$ is the $t$-adic valuation of $\det(g_1,\dots,g_n)$ (Smith normal form). We distinguish two operations on Laurent polynomials: the \emph{projection} to a window of exponents, and the \emph{intersection} of $\Lambda$ with the subspace of vectors supported in that window. They differ in general: for $\Lambda=\C[t](e+tw)+t^2\C[t]w$, the projection of $e+tw$ to degree $0$ is $e\notin\Lambda$. The script uses projection only in the following safe form.
\begin{enumerate}[label=(\arabic*)]
\item Fix $M\ge N$. The vectors $t^kg_i$, $k\ge0$, projected to the window $[{\rm lo},M]$, together with $t^e\C^n$ for $N\le e\le M$, span $\Lambda\cap[{\rm lo},M]$. Every projected vector lies in $\Lambda$, because the discarded terms have exponents above $M\ge N$ and so lie in $t^N\cO^n\subset\Lambda$.
\item Elements of $\Lambda\cap t^j\Lambda^\perp$ have exponents in $[{\rm lo},N-1+j]$, since $\Lambda^\perp\subset t^{N-1}\C[t^{-1}]^n$. Take $M=\max(N,N-1+j)$ and write $x=cR$ with $R$ the spanning matrix of (1). Then $x\in\Lambda\cap t^j\Lambda^\perp$ iff $x$ has no exponent above $N-1+j$ and $B(t^jz,x)=0$ for all $z$ in the projection of $\Lambda$ to $[{\rm lo},N-1]$; only these $z$ matter, because $x$ has no exponent above $N-1+j$.
\item Hence $h^0(\cE_\Lambda(j))=\rank R-\rank(R\,L_j)$, where $L_j$ is the linear map of (2), and all ranks are exact.
\end{enumerate}
By Lemma~\ref{lem:deg}, $\cE_\Lambda=\bigoplus_k\cO(a_k)$ with $\sum_ka_k=-n$, and $h_j=h^0(\cE(j))=\sum_k(a_k+j+1)^+$. Then $h_j-2h_{j-1}+h_{j-2}$ is the number of $k$ with $a_k=-j$. The range of twists is certified: $h_j=0$ for $j\le{\rm lo}-N$, so all $a_k\le N-{\rm lo}-1$; and once $h_{j_1}=nj_1=\chi(\cE(j_1))$, all $a_k\ge-j_1-1$. The script increases $j$ until $h_j=nj$ holds for two consecutive values, and asserts that the multiplicities sum to $n$ and that $\sum_ka_k=-n$. The type $\m$ of $\Lambda$ is the list of positive entries of $(a_k+1)_k$.

\subsection{Tables}
Table~\ref{tab:tau} confirms Lemma~\ref{lem:tau} and its twisted analogue used in the proof of Theorem~\ref{thmF}(ii); every entry lies in $G\,t^{(m,-m)}G$. Table~\ref{tab:bund} confirms Proposition~\ref{prop:bundle}. Tables~\ref{tab:rinc} and~\ref{tab:rtr} confirm Lemmas~\ref{lem:Rinc} and~\ref{lem:Rtr}: for nonzero parameter the computed $h^0$-profile coincides with the closed formula of the proof, for real and non-real $s$, and at the special parameter the type jumps as stated. Table~\ref{tab:smith} confirms the Smith invariants in Lemma~\ref{lem:Kfam}. Table~\ref{tab:tw} evaluates the invariants of Lemma~\ref{lem:twinv} on points $V=gV_{a,b,c}$ with $g\in K_c$, for every admissible $(a,b,c)$ of $\SU(2,3)$ on $\Gr_3(\C^5)$: the twisted signature and $o$ separate the six orbits, while the untwisted signature on the last column only sees $c$.

\begin{table}[htbp]\centering\small
\caption{The matrices $y_\m^{-1}J\,y_\m(\epsilon t)\,J$ on one plane (sympy).}\label{tab:tau}
\renewcommand{\arraystretch}{1.4}
\begin{tabular}{@{}ccc@{}}\toprule
$m$ & $\epsilon=1$ & $\epsilon=-1$\\\midrule
$1$ & $\left[\begin{matrix}0 & - t\\\frac{1}{t} & 0\end{matrix}\right]$ & $\left[\begin{matrix}0 & t\\\frac{1}{t} & 0\end{matrix}\right]$\\
$2$ & $\left[\begin{matrix}0 & - t^{2}\\\frac{1}{t^{2}} & 0\end{matrix}\right]$ & $\left[\begin{matrix}0 & - t^{2}\\\frac{1}{t^{2}} & 0\end{matrix}\right]$\\
$3$ & $\left[\begin{matrix}0 & - t^{3}\\\frac{1}{t^{3}} & 0\end{matrix}\right]$ & $\left[\begin{matrix}0 & t^{3}\\\frac{1}{t^{3}} & 0\end{matrix}\right]$\\
\bottomrule\end{tabular}\end{table}
\begin{table}[htbp]\centering\small
\caption{$h^0(\cE_{\Lambda_{(m)}}(j))$ for $j=-1,\dots,4$ and the resulting splitting of $\cE$ ($\U(1,1)$).}\label{tab:bund}
\begin{tabular}{@{}cccc@{}}\toprule
$m$ & $h^0(\cE(j))$, $j=-1..4$ & splitting of $\cE$ & predicted (Prop.~\ref{prop:bundle})\\\midrule
$0$ & $0,0,2,4,6,8$ & $(-1,-1)$ & $(-1,-1)$\\
$1$ & $0,1,2,4,6,8$ & $(0,-2)$ & $(0,-2)$\\
$2$ & $1,2,3,4,6,8$ & $(1,-3)$ & $(1,-3)$\\
$3$ & $2,3,4,5,6,8$ & $(2,-4)$ & $(2,-4)$\\
\bottomrule\end{tabular}\end{table}
\begin{table}[htbp]\centering\small
\caption{The raising family of Lemma~\ref{lem:Rinc}: $\Lambda_\varepsilon=\C[t](u+p_\varepsilon w)\oplus t^{\mu+1}\C[t]w$ (exact).}\label{tab:rinc}
\begin{tabular}{@{}ccccc@{}}\toprule
$\mu$ & $\varepsilon$ & $h^0(\cE(j))$, $j=-1..4$ & splitting of $\cE$ & type\\\midrule
$0$ & $\frac3{10}$ & $0,0,2,4,6,8$ & $(-1,-1)$ & $\emptyset$\\
$0$ & $-\frac15$ & $0,0,2,4,6,8$ & $(-1,-1)$ & $\emptyset$\\
$0$ & $0$ & $0,1,2,4,6,8$ & $(0,-2)$ & (1)\\
$1$ & $\frac3{10}$ & $0,1,2,4,6,8$ & $(0,-2)$ & (1)\\
$1$ & $-\frac15$ & $0,1,2,4,6,8$ & $(0,-2)$ & (1)\\
$1$ & $0$ & $1,2,3,4,6,8$ & $(1,-3)$ & (2)\\
$2$ & $\frac3{10}$ & $1,2,3,4,6,8$ & $(1,-3)$ & (2)\\
$2$ & $-\frac15$ & $1,2,3,4,6,8$ & $(1,-3)$ & (2)\\
$2$ & $0$ & $2,3,4,5,6,8$ & $(2,-4)$ & (3)\\
$3$ & $\frac3{10}$ & $2,3,4,5,6,8$ & $(2,-4)$ & (3)\\
$3$ & $-\frac15$ & $2,3,4,5,6,8$ & $(2,-4)$ & (3)\\
$3$ & $0$ & $3,4,5,6,7,8$ & $(3,-5)$ & (4)\\
\bottomrule\end{tabular}\end{table}
\begin{table}[htbp]\centering\small
\caption{The box-moving family of Lemma~\ref{lem:Rtr}. ``Formula'' is $[(a+j)^++(b+j)^+]+[(j-a)^++(j-b)^+]$, the $h^0$ of type $(a,b)$; it must agree with the computed profile exactly when $s\ne0$.}\label{tab:rtr}
\begin{tabular}{@{}cccccc@{}}\toprule
$(a,b)$ & $s$ & $h^0(\cE(j))$, $j=-1..4$ & formula & splitting of $\cE$ & type\\\midrule
$(1,1)$ & $\frac7{10}$ & $0,2,4,8,12,16$ & $0,2,4,8,12,16$ & $(0,0,-2,-2)$ & (1,1)\\
$(1,1)$ & $\frac{2i}5$ & $0,2,4,8,12,16$ & $0,2,4,8,12,16$ & $(0,0,-2,-2)$ & (1,1)\\
$(1,1)$ & $0$ & $1,2,5,8,12,16$ & $0,2,4,8,12,16$ & $(1,-1,-1,-3)$ & (2)\\
$(2,1)$ & $\frac7{10}$ & $1,3,5,8,12,16$ & $1,3,5,8,12,16$ & $(1,0,-2,-3)$ & (2,1)\\
$(2,1)$ & $\frac{2i}5$ & $1,3,5,8,12,16$ & $1,3,5,8,12,16$ & $(1,0,-2,-3)$ & (2,1)\\
$(2,1)$ & $0$ & $2,3,6,9,12,16$ & $1,3,5,8,12,16$ & $(2,-1,-1,-4)$ & (3)\\
$(2,2)$ & $\frac7{10}$ & $2,4,6,8,12,16$ & $2,4,6,8,12,16$ & $(1,1,-3,-3)$ & (2,2)\\
$(2,2)$ & $\frac{2i}5$ & $2,4,6,8,12,16$ & $2,4,6,8,12,16$ & $(1,1,-3,-3)$ & (2,2)\\
$(2,2)$ & $0$ & $2,4,6,9,12,16$ & $2,4,6,8,12,16$ & $(2,0,-2,-4)$ & (3,1)\\
$(3,1)$ & $\frac7{10}$ & $2,4,6,9,12,16$ & $2,4,6,9,12,16$ & $(2,0,-2,-4)$ & (3,1)\\
$(3,1)$ & $\frac{2i}5$ & $2,4,6,9,12,16$ & $2,4,6,9,12,16$ & $(2,0,-2,-4)$ & (3,1)\\
$(3,1)$ & $0$ & $3,4,7,10,13,16$ & $2,4,6,9,12,16$ & $(3,-1,-1,-5)$ & (4)\\
$(3,2)$ & $\frac7{10}$ & $3,5,7,9,12,16$ & $3,5,7,9,12,16$ & $(2,1,-3,-4)$ & (3,2)\\
$(3,2)$ & $\frac{2i}5$ & $3,5,7,9,12,16$ & $3,5,7,9,12,16$ & $(2,1,-3,-4)$ & (3,2)\\
$(3,2)$ & $0$ & $3,5,7,10,13,16$ & $3,5,7,9,12,16$ & $(3,0,-2,-5)$ & (4,1)\\
\bottomrule\end{tabular}\end{table}
\begin{table}[htbp]\centering\small
\caption{Smith invariants of the second family of Lemma~\ref{lem:Kfam} ($N=6$) and the resulting $T(\Lambda_{A_s})$.}\label{tab:smith}
\begin{tabular}{@{}cccc@{}}\toprule
$(a,b)$ & $s$ & Smith valuations & parts of $T$\\\midrule
$(3,1)$ & $1$ & $(3,5)$ & $(3,1)$\\
$(3,1)$ & $0$ & $(4,4)$ & $(2,2)$\\
$(4,1)$ & $1$ & $(2,5)$ & $(4,1)$\\
$(4,1)$ & $0$ & $(3,4)$ & $(3,2)$\\
$(4,2)$ & $1$ & $(2,4)$ & $(4,2)$\\
$(4,2)$ & $0$ & $(3,3)$ & $(3,3)$\\
\bottomrule\end{tabular}\end{table}
\begin{table}[htbp]\centering\small
\caption{Twisted and untwisted invariants of points $V=gV_{a,b,c}\in M(a,b,c)\subset\Gr_3(\C^{2+3})$, with $g\in K_c$ an exactly unitary Cayley transform of a random Gaussian-rational skew-Hermitian matrix; signatures by Descartes' rule on the characteristic polynomial.}\label{tab:tw}
\begin{tabular}{@{}cccccc@{}}\toprule
$(a,b,c)$ & $(r,s)$ & $o=p-r+s$ & sig.\ $B^{\rm tw}|_{W'}$ & predicted & sig.\ $B|_{W}$\\\midrule
$(1,1,1)$ & $(1,1)$ & $2$ & $(2,1,2)$ & $(2,1,2)$ & $(1,2,2)$\\
$(0,2,1)$ & $(0,2)$ & $4$ & $(0,3,2)$ & $(0,3,2)$ & $(1,2,2)$\\
$(0,1,2)$ & $(0,1)$ & $3$ & $(0,1,4)$ & $(0,1,4)$ & $(0,1,4)$\\
$(1,2,0)$ & $(1,2)$ & $3$ & $(2,3,0)$ & $(2,3,0)$ & $(2,3,0)$\\
$(2,1,0)$ & $(2,1)$ & $1$ & $(4,1,0)$ & $(4,1,0)$ & $(2,3,0)$\\
$(0,3,0)$ & $(0,3)$ & $5$ & $(0,5,0)$ & $(0,5,0)$ & $(2,3,0)$\\
\bottomrule\end{tabular}\end{table}

\subsection{Root-subgroup lifts}\label{app:roots}
For $\U(2,2)$ with $\m=(2,1)$ (planes $\la e_0,f_0\ra$ and $\la e_1,f_1\ra$), and with $\m=(1)$ and $V_0=\la e_1,f_1\ra$, the lifts in the proof of Proposition~\ref{prop:fibregroups} were checked symbolically with $s=\tfrac32+\tfrac i2$, in the unnormalised basis $u_i=e_i+f_i$, $w'_i=t^{m_i}(e_i-f_i)$ of $Q_\m$:
\begin{itemize}
\item for the real lifts, $\gamma(1/\bar z)^*J\gamma(z)=J$ as Laurent polynomials, so $\gamma\in\LGR$;
\item $y^{-1}\gamma y\in\GL_4(\C[t])$ with invertible value at $t=0$, where the columns of $y$ are the basis above, so $\gamma\Lambda_\m=\Lambda_\m$;
\item the induced matrix $(y^{-1}\gamma y)(0)$ on $Q_\m$ is the stated elementary matrix.
\end{itemize}
All checks pass. On the real side, the induced maps are
\[
w'_0\mapsto w'_0+su_1,\quad w'_0\mapsto w'_0+su_0\ (\text{diagonal root}),\quad u_1\mapsto u_1+su_0,\quad w'_0\mapsto w'_0+sw'_1,
\]
and, for $\m=(1)$ with $v=e_1$, the maps $v\mapsto v+su_0$ and $w'_0\mapsto w'_0+sv$ induced by $\exp X$ with $X^3=0$. On the symmetric side the lifts of the proof induce $u_0\mapsto u_0+su_1$ (equal constant entries), $w'_1\mapsto w'_1+sw'_0$ (equal entries $st$), $u_1\mapsto u_1+sw'_0$ (opposite entries $\pm st^2$), $u_0\mapsto u_0+sw'_0$ (diagonal entries $1\pm st^2$), $u_0\mapsto u_0+se_1$ and $e_1\mapsto e_1+\frac s2w'_0$.

\subsection{Random search}
To locate degenerations from type $(1,1)$ to type $(2)$, we perturbed the generators $u_1,t^2w_1,u_2,w_2$ of $\Lambda_{(2)}\oplus\Lambda_\emptyset$ for $\U(2,2)$ in $300$ random sparse directions, with Gaussian-rational coefficients of size at most $0.09$ in degrees $0$ and $1$, and computed the types exactly. The counts were: $\emptyset$: $211$; $(1)$: $38$; $(2)$: $41$; $(1,1)$: $10$. Every computation passed the certification of Section~\ref{app:method}; in particular $\sum_ka_k=-4$ in each case. The lattices of type $(1,1)$ arbitrarily close to a lattice of type $(2)$ illustrate Lemma~\ref{lem:Rtr}, and the edge $(1,1)$--$(2)$ of Figure~\ref{fig:hasse}.

\subsection*{Code availability}
The script \texttt{verify\_matsuki\_loop\_v2.py} used for the computations of Appendix~\ref{sec:verify}, and its complete output, are supplied as ancillary files with the arXiv version of this paper.


\begin{thebibliography}{99}

\bibitem{BL02} R.~Bremigan and J.~Lorch, \emph{Orbit duality for flag manifolds}, Manuscripta Math. \textbf{109} (2002), 233--261.

\bibitem{Brylawski} T.~Brylawski, \emph{The lattice of integer partitions}, Discrete Math. \textbf{6} (1973), 201--219.

\bibitem{CY} T.-H.~Chen and L.~Yi, \emph{Matsuki duality for loop groups}, preprint, arXiv:2604.15712v2 (2026), \url{https://arxiv.org/abs/2604.15712}.

\bibitem{CY23} T.-H.~Chen and L.~Yi, \emph{Singularities of orbit closures in loop spaces of symmetric varieties}, preprint, arXiv:2310.20006v4; earlier versions titled \emph{Slices in the loop spaces of symmetric varieties and the formality conjecture}, \url{https://arxiv.org/abs/2310.20006}.

\bibitem{ChenNadler} T.-H.~Chen and D.~Nadler, \emph{Real groups, symmetric varieties and Langlands duality}, preprint, arXiv:2403.13995 (2024), \url{https://arxiv.org/abs/2403.13995}.

\bibitem{GL01} V.~M.~Gichev and I.~A.~Latypov, \emph{Polynomially convex orbits of compact Lie groups}, Transform. Groups \textbf{6} (2001), 321--331.

\bibitem{Jin} Y.~Jin, \emph{On the Hecke module of $\GL_n(k[\![z]\!])\backslash\GL_n(k(\!(z)\!))/\GL_n(k(\!(z^2)\!))$}, preprint, arXiv:2406.19017 (2024), \url{https://arxiv.org/abs/2406.19017}; also PhD thesis, California Institute of Technology, 2024.

\bibitem{KZ03} W.~Kaup and D.~Zaitsev, \emph{On the CR-structure of compact group orbits associated with bounded symmetric domains}, Invent. Math. \textbf{153} (2003), 45--104.

\bibitem{Mac} I.~G.~Macdonald, ``Symmetric Functions and Hall Polynomials'', 2nd ed., Oxford University Press, 1995.

\bibitem{MOA} A.~W.~Marshall, I.~Olkin and B.~C.~Arnold, ``Inequalities: Theory of Majorization and Its Applications'', 2nd ed., Springer, New York, 2011.

\bibitem{Matsuki79} T.~Matsuki, \emph{The orbits of affine symmetric spaces under the action of minimal parabolic subgroups}, J. Math. Soc. Japan \textbf{31} (1979), 331--357.

\bibitem{Matsuki88} T.~Matsuki, \emph{Closure relations for orbits on affine symmetric spaces under the action of parabolic subgroups. Intersections of associated orbits}, Hiroshima Math. J. \textbf{18} (1988), 59--67.

\bibitem{MUV92} I.~Mirkovi\'c, T.~Uzawa and K.~Vilonen, \emph{Matsuki correspondence for sheaves}, Invent. Math. \textbf{109} (1992), 231--245.

\bibitem{Nad04} D.~Nadler, \emph{Matsuki correspondence for the affine Grassmannian}, Duke Math. J. \textbf{124} (2004), 421--457.

\bibitem{PS86} A.~Pressley and G.~Segal, ``Loop Groups'', Oxford University Press, 1986.

\bibitem{Tong} K.~H.~Tong, \emph{Type AIII orbits in the affine flag variety of type A}, preprint, arXiv:2501.16269v2 (2026), \url{https://arxiv.org/abs/2501.16269}; extended abstract: \emph{Orbits in the affine flag variety of type A}, S\'em. Lothar. Combin. \textbf{93B} (2025), Art.~37 (FPSAC 2025).

\bibitem{UllahAnnali} I.~Ullah, \emph{Holomorphic functions and hulls of Matsuki-dual orbits of $\SU(p,q)$ in complex Grassmannians}, preprint (2026), arXiv:2610.41828, \url{https://doi.org/10.48550/arXiv.2610.41828}.

\bibitem{Zhu} X.~Zhu, \emph{An introduction to affine Grassmannians and the geometric Satake equivalence}, in: Geometry of Moduli Spaces and Representation Theory, IAS/Park City Math. Ser. \textbf{24}, AMS, 2017, 59--154.

\end{thebibliography}
\end{document}